\documentclass[10pt,a4paper,oneside]{amsart}
\usepackage[T1]{fontenc}
\usepackage[utf8]{inputenc}
\usepackage[english]{babel}

\usepackage{geometry}                               
\usepackage{lipsum}

\usepackage{mathtools,amssymb}                      
\usepackage{colonequals,mathdots}                   
\usepackage{amsthm}                                 

\usepackage{microtype}                              
\usepackage{graphicx,xcolor,scalerel}               
\usepackage{tikz-cd,quiver}                         
\usepackage{enumitem}                               

\usepackage{csquotes}
\usepackage[
    backend=biber,
    style=alphabetic,
    url = false,
    maxbibnames=999,
    maxalphanames=999,
    useprefix=true
]{biblatex}       
\DeclareSourcemap{
  \maps[datatype=bibtex]{
    \map{
      \step[fieldsource=howpublished]
      \step[fieldset=url, origfieldval]
      \step[fieldset=howpublished, null]
    }
  }
}           
\DeclareLabelalphaNameTemplate{
    \namepart[use=true, pre=true, strwidth=1]{prefix}
    \namepart[compound=true]{family}
}           %

\DeclareUnicodeCharacter{03C7}{\ensuremath{\chi}}

\usepackage{xurl}                                   
\usepackage[colorlinks]{hyperref}                   
\usepackage[nameinlink,capitalize]{cleveref}        

\usepackage{lmodern,mathrsfs}

\theoremstyle{plain} 
    \newtheorem{theorem}{Theorem}[section]          
    \newtheorem{proposition}[theorem]{Proposition}
    \newtheorem{lemma}[theorem]{Lemma}
    \newtheorem{definition}[theorem]{Definition}
    \newtheorem{theoremletter}{Theorem}     
\theoremstyle{definition}
    \newtheorem{example}[theorem]{Example}
    \newtheorem{notation}[theorem]{Notation}
\theoremstyle{remark}
    \newtheorem{remark}[theorem]{Remark}  

\AddToHook{env/corollary/begin}{\crefalias{theorem}{corollary}}     
\AddToHook{env/proposition/begin}{\crefalias{theorem}{proposition}}
\AddToHook{env/lemma/begin}{\crefalias{theorem}{lemma}}

\AddToHook{env/definition/begin}{\crefalias{theorem}{definition}}
\AddToHook{env/example/begin}{\crefalias{theorem}{example}}
\AddToHook{env/notation/begin}{\crefalias{theorem}{notation}}
\AddToHook{env/remark/begin}{\crefalias{theorem}{remark}}

\DeclareMathOperator{\id}{id}               
\DeclareMathOperator{\im}{im}               
\DeclareMathOperator{\pr}{pr}               

\DeclareMathOperator{\codim}{codim}         
\DeclareMathOperator{\supp}{supp}           
\DeclareMathOperator{\rank}{rank}           
\DeclareMathOperator{\rk}{rk}
\DeclareMathOperator{\tr}{tr}               
\DeclareMathOperator{\Sym}{Sym}             
\DeclareMathOperator{\Spec}{Spec}           

\DeclareMathOperator{\Der}{D}               
\DeclareMathOperator{\Hcoh}{H}              
\DeclareMathOperator{\IHcoh}{IH}            
\DeclareMathOperator{\hcoh}{h}              
\DeclareMathOperator{\localcoh}{\sheaf{H}}      
\DeclareMathOperator{\pervcoh}{{}^\mathfrak{p}\!\localcoh}     

\DeclareMathOperator{\Jac}{Jac}             
\DeclareMathOperator{\Pic}{Pic}             
\DeclareMathOperator{\Hilb}{Hilb}           

\DeclareMathOperator{\Hom}{Hom}

\DeclareMathOperator{\Ext}{Ext}
\DeclareMathOperator{\Tor}{Tor}

\DeclareMathOperator{\sheafHom}{\sheaf{H} \kern -0.5pt \mathit{om} }
\DeclareMathOperator{\sheafEnd}{\sheaf{E} \kern -0.5pt \mathit{nd} }
\DeclareMathOperator{\sheafExt}{\sheaf{E} \kern -0.5pt \mathit{xt} }
\DeclareMathOperator{\sheafTor}{\sheaf{T} \kern -1.5pt \mathit{or} }

\let\temp\phi
\let\phi\varphi
\let\varphi\temp
\let\temp\epsilon
\let\epsilon\varepsilon
\let\varepsilon\temp
\renewcommand{\tilde}{\widetilde}
\renewcommand{\hat}{\widehat}
\renewcommand{\bar}{\overline}
\renewcommand{\emptyset}{\varnothing}
\renewcommand{\setminus}{\smallsetminus}

\newcommand*{\sheaf}[1]{\mathcal{#1}}       
\newcommand{\category}[1]{\mathrm{#1}}      

\newcommand{\Perv}{\category{Perv}}         
\newcommand{\MHM}{\category{MHM}}           

\renewcommand{\O}{\sheaf{O}}                
\newcommand{\IC}{\mathrm{IC}}               

\newcommand*{\tors}{\mathrm{tors}}          
\newcommand*{\tf}{\mathrm{tf}}              
\newcommand*{\red}{\mathrm{red}}            
\newcommand*{\sm}{\mathrm{sm}}              

\newcommand{\closedhookrightarrow}{
  \mathrel{
    \ooalign{
      $\hookrightarrow$\cr
      \hidewidth
      \kern+0.1em
      \tikz[baseline=-0.55ex]{
        \draw[line width=.5pt]
          (-0.1em,-0.18em) -- (0.1em,0.18em);
      }
      \hidewidth\cr
    }
  }
}               

\title{Full support conjecture for certain Beauville--Mukai systems}
\author{Michele Tamagnone}
\date{}

\begin{document}

\begin{abstract}
   Let $(S,H)$ be a polarized K3 surface. We determine the summands of the Decomposition Theorem for the Beauville--Mukai system with Mukai vector $(0,2H,\chi)$. If $\chi$ is even, the summands have full support. A key ingredient to attain the result is the study of the compactified Jacobians of double curves whose reduction is not necessarily smooth, which is of independent interest.
\end{abstract}

\maketitle
\thispagestyle{empty}

\setcounter{tocdepth}{1}
\tableofcontents

\section*{Introduction}

    We work over the field of complex numbers \( \mathbb{C} \).
    Let \( S \) be a K3 surface, \( H \) an ample divisor on \( S \) of genus \( g \geq 2 \) and suppose that \( \Pic(S) = \mathbb{Z}H \). Let \( \chi \) be an integer.
    
    We consider the \emph{Mukai space} \( M_S(v) \) with Mukai vector \( v = (0,2H,\chi) \). This is the moduli space of 1-dimensional semistable sheaves \( F \) with Euler characteristic \( \chi \) and whose (Fitting) support \( \supp(F) \) lies in the linear system \( |2H| \). The assignment \( F \mapsto \supp(F) \) defines a fibration known as the \emph{Beauville--Mukai system},
    \[
        f \colon M_S(v) \to |2H| .
    \]
    In this paper, we study how the existence of this fibration decomposes the cohomology of \( M_S(v) \).

    If the Euler characteristic \( \chi \) is odd, the Mukai vector \( v \) is primitive (i.e. not the multiple of another vector) and \( M_S(v) \) is smooth. It is deformation equivalent to \( S^{[4g-3]} \), the Hilbert scheme of \(4g-3\) points on \( S \), whose cohomology was computed by Göttsche and Soergel \cite[Thm.\ 2]{GottscheSoergel-PerverseSheavesCohomology-1993}. If \( \chi \) is even \( v = 2v_\mathrm{pr} \) is twice a primitive vector, the integer 2 being the \emph{non-primitivity index} of \( v \). Then the Mukai space \( M_S(v) \) is singular and it is more natural to study its \emph{intersection cohomology} \( \IHcoh^\bullet(M_S(v), \mathbb{Q}) \) rather than rational cohomology. Up to shifts, this is obtained as the hypercohomology of a perverse sheaf \( \IC_{M_S(v)} \) whose restriction to the regular locus coincides with the constant sheaf.

    \subsection*{Full support property}

    If \( C \in |2H| \) is a smooth curve, the pushforward along the inclusion \( C \hookrightarrow S \) of a line bundle on \( C \) defines a point in \( M_S(v) \) with support \( C \). Actually, this example fully characterizes the fiber \( f^{-1}(C) = \Jac^{\chi}(C) \), the Jacobian variety parameterizing line bundles of Euler characterisitc \( \chi \), and over the locus \( |2H|^\circ \) of smooth curves \( f \) can be identified with
    \[
        \Jac(\mathcal{C}/|2H|^\circ) \to |2H|^\circ ,
    \]
    the relative Jacobian variety over the universal curve \( g \colon \mathcal{C} \to |2H|^\circ \). By Deligne's theorem \cite[Thm.~2.1]{Deligne-TheoremeLefschetzCriteres-1968}, we then have a splitting
    \begin{equation}
    \label{intro: Deligne's DT over the smooth locus of BM system}
        \mathrm{R}f_* \mathbb{Q}_{f^{-1}(|2H|^\circ)} = \bigoplus_{i} \bigwedge^i \mathrm{R}^1 g_* \mathbb{Q}_\mathcal{C} [-i] ,
    \end{equation}
    which only concerns the variation of Hodge structures of abelian varieties. In particular, every summand of \( \mathrm{R}f_* \mathbb{Q}_{f^{-1}(|2H|^\circ)} \) is supported on the whole \( |2H|^\circ \); when this happens, we say that \( f|_{f^{-1}(|2H|^\circ)} \) has \emph{full support}. While Deligne's theorem ensures that a smooth morphism always has full support, this can fail for non-smooth maps: for example, if \( \pi \colon \mathrm{Bl}_Y X \to X \) denotes the blow up of a smooth variety along  a smooth subvariety, \( \mathrm{R}\pi_*\mathbb{Q}_{\mathrm{Bl}_Y X} \) has summands supported on \( Y \). 

    Deligne's theorem can be generalized to the Decomposition Theorem \cite[Thm.\ 6.2.5]{BeilinsonBernsteinDeligneEtAl-FaisceauxPervers-2018}, which affirms that there is an isomorphism in the derived category of constructible sheaves
    \begin{equation}
        \label{intro: classic DT}
        \mathrm{R}f_* \IC_{M_S(v)} \simeq \bigoplus_{\substack{i\in \mathbb{Z}, \\ Z \subset |2H|}} \IC_Z(L_Z)[-i],
    \end{equation}
    where each \emph{support} \( Z \) is closed subsets of \( |2H| \), \( L_Z \) is a local system on an open subset of \( Z \), and \( \IC(L_Z) \) is the \emph{intersection complex} of \( Z \) with coefficients in \( L_Z \). Usually, it is quite challenging to determine the supports of a decomposition theorem and full support properties are quite rare. When they do appear, they come with important applications: a full support statement for the parabolic Hitchin map is used by Maulik and Shen in their proof of the P=W conjecture \cite[Thm.~3.2]{MaulikShen-$PW$Conjecture$mathrmGL_n$-2024}.

    The main result of the paper is showing that the full support property of \eqref{intro: Deligne's DT over the smooth locus of BM system} extends over the whole base.

    \begin{theoremletter}[Full support for the Beauville--Mukai system of non-primitivity index 2]
    \label{intro: full supp for BM system}
        If \( \chi \) is even, there is an isomorphism
        \begin{equation}
        \label{intro: eq DT for BM system, chi even}
            \mathrm{R} f_* \IC_{M_S(v)} \simeq \bigoplus_{i\in \mathbb{Z}} \IC_{|2H|} \bigg( \bigwedge^i \mathrm{R}^1 g_* \mathbb{Q}_\mathcal{C} \bigg) [-i]
        \end{equation}
        in the derived category of constructible sheaves.  
    \end{theoremletter}

    This appears as \cref{thm: Ngo DT for n m} in the text, where we also establish the supports of \( \mathrm{R} f_* \mathbb{Q}_{M_S(v)} \) for \( \chi \) odd. The statement is refined to the derived category of Saito's mixed Hodge modules \cite{Saito-MixedHodgeModules-1990} which we introduce in \cref{subsection: Ngo Decomposition Theorem}. 

    The full support property in particular means that the intersection cohomology of \( M_S(v) \) is fully determined by the restriction of \( f \) to the smooth locus. In \cref{subsection: Intersection Betti numbers and Hodge diamond}, we are able to isolate the RHS of \eqref{intro: eq DT for BM system, chi even} via auxiliary decomposition theorems and express it in terms of better known cohomologies, giving an explicit algorithm to compute the intersection Hodge diamond.

    \subsection*{Compactified Jacobians} 
    
    The main technical tool we employ to prove \cref{intro: full supp for BM system} is Ngo's Support Theorem \cite[Thm.~7.2.1]{Ngo-LemmeFondamentalPour-2010}, which states that a support \( Z \) that appears in \( \mathrm{R} f_* \IC_{M_S(v)} \) must satisfy certain constraints, detailed in \cref{thm: Ngo DT}. In particular the local systems \( L_Z \) in \eqref{intro: classic DT} appear as direct summands of the top degree higher direct image \( \mathrm{R}^{8g-6} f_* \mathbb{Q}_{M_S(v)} \), which parameterizes the irreducible components of the fiber of \( f \).

    The fiber of the Beavuille--Mukai system over an arbitrary non-necessarily smooth curve \( C \in |2H| \) is the moduli space \( M_C(1,\chi) \) of semistable rank 1 torsion-free sheaves, often called \emph{compactified Jacobian}. To exclude most summands, we are thus motivated to  enumerate the irreducible components of the compactified Jacobian of curves in the linear system \( |2H| \). 

    In the case \( C \) is integral it is a classical result that the compactified Jacobian is irreducible \cite{AltmanIarrobinoKleiman-IrreducibilityCompactifiedJacobian-1977,Rego-CompactifiedJacobian-1980}. The number of irreducible components of \( M_C(1,\chi) \) is established more in general when \( C \) is reduced \cite[Cor.~5.14]{meloFineCompactifiedJacobians2017}. The question becomes most complicated when dealing with non-reduced schematic structures: we obtain a double curve \( 2C \subset S \) with the property that the ideal sheaf \( I \) of \( C \) inside \( 2C \) is a line bundle on \( C \). Since \( S \) is K3 adjunction gives \( I = \omega_C \). We call these kinds of double curves \emph{ribbons}.

    Sheaves on ribbons have mostly been studied when the reduction is smooth. Here, many tools have been introduced by Drézet \cite{Drezet-FaisceauxCoherentsCourbes-2006,Drezet-FaisceauxSansTorsion-2009,Drezet-ConditionsDexistenceFaisceaux-2011,Drezet-NonreducedModuliSpaces-2017} and an actual computation of the irreducible components of the compactified Jacobian was done by Donagi, Ein, and Lazarsfeld \cite[Thm.\ 3.2]{DonagiEinLazarsfeld-NilpotentConesSheaves-1997}. An extension to the case where \( I \) has arbitrary degree can be found in \cite{SavareseViviani-ModuliSheavesRibbons-2025}. However, little literature seems to be present in the case where the reduction is singular: in the case where the genus of \( C \) is 2, an analysis has been carried out in \cite[§ 4.3]{deCataldoRapagnettaSacca-HodgeNumbersOGrady-2021}. We show the following.

    \begin{theoremletter}
    \label{intro: irred cpts of com Jac of ribbons}
        Let \( 2C \) be a ribbon whose reduction \( C \) is integral and with planar singularities, of arithmetic genus \( g \). Suppose the ideal sheaf of \( C \) inside \( 2C \) is the canonical line bundle \( \omega_C \). Then \( M_{2C}(1,\chi) \) has \( g \) irreducible components.     
    \end{theoremletter}

    This appears as \cref{prop: irred comps of the fibers over non-reduced locus} in the text. While the statement generalizes \cite[Prop.s~4.3.10 and 4.3.16]{deCataldoRapagnettaSacca-HodgeNumbersOGrady-2021}, the method for the proof is different. The key step involves deforming a sheaf on \( 2C \) so that its behavior at the singular points of \( 2C \) is that of a locally free sheaf;  the proof is then essentially reduced to the case where the reduction is smooth.

    \subsection*{Relation to other works} 
    
    If \( \chi \) is even, \( M_S(v) \) is singular. If further \( g = 2 \), the blow up along the singular locus yields a resolution which is deformation equivalent to O'Grady's 10-dimensional example of hyperkähler manifold \cite{OGrady-DesingularizedModuliSpaces-1999}. Its cohomology was studied by de Cataldo, Rapagnetta, and Saccà in \cite{deCataldoRapagnettaSacca-HodgeNumbersOGrady-2021} again by means of decomposition theorem and Ngô's support theorem. The current work can thus be seen as a natural generalization of the techniques of \cite{deCataldoRapagnettaSacca-HodgeNumbersOGrady-2021} to higher genera. 

    The statement of \cref{intro: full supp for BM system} fits into the framework of the Hodge-to-singular correspondence introduced by Mauri and Migliorini \cite{MauriMigliorini-HodgetosingularCorrespondenceReduced-2024}. Roughly, this states that the more singular the moduli space is, the simpler the corresponding decomposition theorem is. Indeed, in our case if \( \chi \) is odd, \( M_S(v) \) is smooth but we verify that \( \mathrm{R}f_* \mathbb{Q}_{M_S(v)} \) has an extra summand other than the fully supported one; if \( \chi \) is even, a singular stratum appears in \( M_S(v) \) but \( \mathrm{R}f_*\IC_{M_S(v)} \) has full support. The correspondence in \textit{loc.\ cit.}\ is proved over the locus of reduced curves and stated in terms of Higgs bundles, but it applies with no change to the context of sheaves on a K3 surface. 
    
    Mauri and Migliorini also state and prove the full support conjecture for the Hitchin system in rank 2 over the whole base. This is analogous to our result for the Beauville--Mukai system of non-primitivity index 2, and both systems can be described as relative compactified Jacobians. In the latter however more singular curves appear which are not present in the former. This added difficulty is handled by \cref{intro: irred cpts of com Jac of ribbons}.

    Recently Davison, Hennecart, Kinjo, Schiffmann, and Vasserot \cite{DavisonHennecartKinjoEtAl-HeckeOperatorsSymplectic-2026} have proved Toda's \( \chi \)-independence for conjecture for the BPS cohomology of moduli spaces of 1-dimensional sheaves on symplectic surfaces. A crucial point in their argument is endowing a complex obtained from BPS sheaves with the action of the cohomological Hall algebra of 0-dimensional sheaves by means of Hecke modifications. In particular, they obtain a formula for the intersection Betti numbers of Mukai spaces in every non-primitivity index \cite[Eq.\ (6.23)]{DavisonHennecartKinjoEtAl-HeckeOperatorsSymplectic-2026}. However, their results do not prescribe the shape of the summands of the decomposition theorem for the Beauville--Mukai system, which remains of independent interest. While in \textit{loc.\ cit.}\ the techniques have a more representation-theoretic flavor, we employ a more geometric approach.

    \subsection*{Acknowledgments} 

    This paper was written as part of the author's PhD studies. The author would like to thank his advisors, Mirko Mauri and Emanuele Macrì, for their help and support.
    
    No AI tool was used to generate the ideas presented in the proofs, nor to write up this document.

\section{Preliminaries and set up} 
    \label{section: preliminaries}

Let \((S,H)\) be a polarized K3 surface. Suppose \( (S,H) \) to be general in moduli so that \( \Pic(S) = \mathbb{Z}H \); in particular all curves in the linear system \( |H| \) are integral. We may assume the divisor \( H \) to be smooth and set \( g \geq 2\) to be its genus. Let \( \chi \) be an integer.

\subsection{The Beauville--Mukai system}
\label{subsection: Mukai space}

    Fix the Mukai vector \( v = (0,2H,\chi) \in \Hcoh ^{\bullet} ( S, \mathbb{Z} ) \) . The \emph{Mukai space} \( M_S(v) \) is the good moduli space of pure \( H \)-Gieseker-semistable sheaves on \(S\) with Mukai vector \( v \). We refer to \cite[Ch.\ 4]{HuybrechtsLehn-GeometryModuliSpaces-2010} for the construction. In the following, we will often simply say `semistable' for `H-Gieseker-semistable'. This is a normal irreducible projective variety \cite[Thm.\ 4.4]{KaledinLehnSorger-SingularSymplecticModuli-2006} of dimension 
    \begin{equation}
    \label{eq: dimension of M_S(v)}
        \dim M_S(v) = v^2 + 2 = 4H^2 +2 = 8g-6,
    \end{equation}
    where \( H^2 = 2g-2 \) by the adjunction formula. 
    
   The points of \( M_S(v) \) are S-equivalence classes of semistable sheaves: two sheaves are identified if they have isomorphic graded object associated to the Jordan--Hölder filtration \cite[§\ 1.5]{HuybrechtsLehn-GeometryModuliSpaces-2010}.  Recall that a semistable sheaf which is the direct sum of stables is called \emph{polystable}. Thus every point has a unique polystable representative. The singular locus is precisely that of strictly polystable sheaves \cite[Prop.~6.1]{KaledinLehnSorger-SingularSymplecticModuli-2006}; we denote the smooth, stable locus by \( M_S^\mathrm{st}(v) \).

    A sheaf \( F \) in \( M_S(v) \) is 1-dimensional, with first Chern class \( 2H \) and Euler characteristic \( \chi \). The Hilbert polynomial of a 1-dimensional sheaf \( G \) is 
    \[
        P_F(t) \colonequals \chi(S,G\otimes\O_S(tH)) = (c_1(G)\cdot H) t + \chi(G),
    \]
    so the (semi-)stability condition for \( F \) becomes
    \begin{equation}
    \label{eq: (semi-)stability for 1 dim sheaves}
        \frac{\chi(G)}{c_1(G)\cdot H} > \frac{\chi}{2H\cdot H} = \frac{\chi}{2(2g-2)} \qquad \text{(respectively, \(\geq\))}
    \end{equation}
    for all pure proper quotients \(F \twoheadrightarrow G\).

    \begin{example}
    \label{ex: line bdls define pts of Mukai space}
        Let \( C \) be a smooth curve in the linear system \( |2H| \). By adjunction, \( C \) has genus \( 4g-3 \) and a line bundle on \( C \) of degree \( \chi + 4g-4 \) defines, via pushforward along \( C \hookrightarrow S \), a point of \( M^\mathrm{st}_S(v) \). The stability condition \eqref{eq: (semi-)stability for 1 dim sheaves} is trivially satisfied since there exists no pure proper quotient. 
    \end{example}

    Rather than considering the usual schematic support of a sheaf, we adopt the following definition which is better suited to work in families.

    \begin{definition}
        Let \(F\) be a pure 1-dimensional sheaf on the smooth surface \(S\). By the Auslander--Buchsbaum formula, \(F\) admits a resolution of length 1
        \[
            0 \to E_1 \xrightarrow[]{j} E_0 \to F \to 0
        \]
        where \(E_0,E_1\) are locally free of the same rank. The \emph{Fitting support} of \(F\), denoted \(\supp(F)\), is the zero locus of \(\det j \colon \det E_1 \to \det E_0\). It is invariant of the chosen resolution \cite[\href{https://stacks.math.columbia.edu/tag/0C3C}{Tag 0C3C}]{Stacksprojectauthors-StacksProject-}. 
    \end{definition}

    To remark the difference with the schematic support, let \( C \) be a smooth curve in \( |H| \), and let \( E \) be vector bundle of rank 2 on \( C \) of degree \( \chi + 2(4g-4) \). When pushed forward to \( S \), the schematic support of \( E \) is \( C \) while its Fitting support is the divisor \( 2C \subset S \).

    The Fitting support always contains the schematic support. If \( F \) is a 1-dimensional sheaf, \( \supp(F) \) represents the first Chern class \(c_1(F) \in \Hcoh ^{2} ( S, \mathbb{Z} ) \). Thus if \( F \in M_S(v) \), \(\supp(F)\) is a curve in the linear system \( |2H| \), and we use this assignment to define a morphism following Beauville \cite{Beauville-SystemesHamiltoniensCompletement-1991}.

    \begin{definition}
        The \emph{Beauville--Mukai system} is the fibration
        \begin{equation}
        \label{eq: def of BM system}
        \begin{split}
            f \colon M_S(v) &\to |2H| \\
            F &\mapsto \supp(F).
        \end{split}
        \end{equation} 
    \end{definition}

    By Riemann--Roch and Kodaira vanishing \(\hcoh^0(S,\O_S(2H)) = \frac{1}{2}{(2H)^2} + 2 = 4g-2\) so that 
    \[
        |2H| \simeq \mathbb{P}^{4g-3}.
    \] 
    The general element of \( |2H| \) is a smooth curve of genus \( 4g-3 \).


\subsection{Symplectic varieties}

    We define singular symplectic varieties as in \cite{Beauville-SymplecticSingularities-2000}. 

    \begin{definition}
    \label{def: symplectic variety}
        A normal variety \( M \) is \emph{symplectic} if:
        \begin{itemize}
            \item The smooth locus \( M^\mathrm{sm} \subset M \) admits a \emph{symplectic form} \( \sigma \), i.e.\ a non-degenerate closed holomorphic 2-form \( \sigma \in \Hcoh ^{0} ( M^\mathrm{sm}, \Omega_{M^\mathrm{sm}}^2 ) \), 
            \item For any resolution of singularities \( \pi \colon \tilde M \to M \), the pullback \( \pi^*\sigma \) of \( \sigma \) to \( \pi^{-1}(M^\mathrm{sm}) \) extends to a holomorphic 2-form \( \tilde \sigma \) on the whole \( \tilde M \).
        \end{itemize} 
    \end{definition}

    Note that in the definition, crucially, \( \tilde \sigma \) needs not to be non-degenerate on the exceptional locus. When it does that happen that \( \tilde \sigma \) is non-degenerate, i.e.\ a symplectic form, on the whole \( \tilde M \),  we say that \( \pi \colon \tilde M \to M \) is a \emph{symplectic resolution}.

    \begin{proposition}
        The smooth locus \( M^\mathrm{st}_S(v) \) of the Mukai space can be endowed with a symplectic form making \( M_S(v) \) in a symplectic variety. 
    \end{proposition}

    \begin{proof}
        See \cite[Thm.~6.2]{KaledinLehnSorger-SingularSymplecticModuli-2006}. We briefly sketch Mukai's construction of the symplectic form on \( M^\mathrm{st}_S(v) \) \cite[Thm.~0.1]{Mukai-SymplecticStructureModuli-1984}. Deformation theory identifies the tangent space at a stable sheaf \( F \) with \( T_F M_S(v) = \Ext^1_S (F,F) \). Then the pairing is defined by taking the trace of the Yoneda product,
        \[
            \Ext^1_S(F,F) \wedge \Ext^1_S(F,F) \xrightarrow{\smile} \Ext^2_S(F,F) \xrightarrow{\tr} \Hcoh ^{2} ( S,\O_S )  \simeq \Hcoh ^{0} ( S, \Omega^2_S )  \simeq \mathbb{C},
        \]
        where the first isomorphism is Serre duality, and the second comes from choosing a symplectic form on \( S \) trivializing the canonical bundle \( \Omega^2_S \).
    \end{proof}

    For a polystable sheaf \( F = F_1 \oplus F_2 \in M_S(v) \) to exist, \( v \) must clearly satisfy
    \[
        v = v_1 + v_2 ,
    \]
    where \( v_i \) denotes the Mukai vector of \( F_i \). Since \( \Pic(S) = \mathbb{Z}H \), the semistability condition \eqref{eq: (semi-)stability for 1 dim sheaves} then implies \( v_1 = v_2 \). 

    Hence if \( v \) is \emph{primitive}, i.e.\ it cannot be written as a nontrivial multiple of another Mukai vector, \( M_S(v) \) is smooth. Indeed, the computation above shows that any semistable sheaf is stable. Clearly this happens iff the Euler characteristic \( \chi \) is odd. Yoshioka \cite[Thm.~8.1]{Yoshioka-ModuliSpacesStable-2001} showed that in this case \(M_S(v)\) is deformation equivalent to \(S^{[4g-3]}\), the Hilbert scheme of \( 4g-3 \) points on \(S\), whose Hodge numbers have been computed by Göttsche and Soergel \cite[Thm.~2]{GottscheSoergel-PerverseSheavesCohomology-1993}. We reduce the computation of the Hodge numbers of the singular Mukai spaces to the smooth one using their decomposition theorems.

    For \( \chi \) even, \( v \) is non-primitive. The singular symplectic variety \( M_S(v) \) admits a symplectic resolution if \( g=2 \) \cite[Thm.~1.1]{LehnSorger-SingulariteOGrady-2006} while a symplectic resolution does not exist if \( g \geq 3 \) \cite[Thm.~6.2]{KaledinLehnSorger-SingularSymplecticModuli-2006}. For \( g=2 \), the desingularization is deformation equivalent to O'Grady's 10-dimensional example OG10 of hyperkähler manifold \cite{OGrady-DesingularizedModuliSpaces-1999}; although to get OG10 one starts with the Mukai vector \( (2,0,-2) \), the two are deformation equivalent by \cite[Thm.~1.6]{PeregoRapagnetta-DeformationOGradyModuli-2013}. The cohomology of OG10 was studied in \cite{deCataldoRapagnettaSacca-HodgeNumbersOGrady-2021}.

    \begin{definition}
        Let \( M \) be a symplectic variety, with symplectic form \( \sigma \). An integral subvariety \( L \subset M \) with \( L \cap M^\mathrm{sm} \neq \emptyset \) is \emph{isotropic} if \( \sigma|_{L^\mathrm{sm} \cap M^\mathrm{sm}} = 0 \). Note that this implies \( \dim L \leq \frac{1}{2}\dim M \), and if equality is attained we say that \( L \) is \emph{Lagrangian}.

        A \emph{Lagrangian fibration} is a proper surjective morphism \( f \colon M \to B \) with connected fibers onto a normal base \( B \) whose general fiber is a Lagrangian subvariety of \( M \).
    \end{definition}

    \begin{remark}
    \label{rmk: Lagr fibr is equidim}
        If \( f \colon M \to B \) is a Lagrangian fibration, then every irreducible component of each fiber of \( f \) does intersect \( M^\mathrm{sm} \) and is Lagrangian, see \cite[Thm.~17]{Schwald-FujikiRelationsFibrations-2020}. In particular \( f \) is equidimensional.
    \end{remark}

    \begin{theorem}
    \label{thm: BM system is a Lagr fibr}
        The Beauville--Mukai system \( f \colon M_S(v) \to |2H| \) is a Lagrangian fibration. 
    \end{theorem}  

    \cref{ex: line bdls define pts of Mukai space} characterizes the fiber of the Beauville--Mukai system above a smooth curve \( C \in |2H| \). Indeed \( f^{-1}(C) \) can be identified with \( \Jac^{\chi} (C) \), the Jacobian variety parameterizing line bundles on \( C \) of Euler characteristic \( \chi \). See the following \cref{subsection: compactified Jacobians} for more details. Note that this general fiber \( \Jac^{\chi} (C) \) is an abelian torsor, as prescribed by the complex version of the Liouville--Arnold theorem. It is one of the objectives of this work is to give a better description of the fibers over non-smooth curves.

    \begin{proof}[Proof of \cref{thm: BM system is a Lagr fibr}]
        This was proven by Beauville \cite[Prop.~2]{Beauville-SystemesHamiltoniensCompletement-1991} in the case of Mukai vector \( (0,H,\chi) \), but the proof works \textit{verbatim} for \( v = (0,2H,\chi) \). Indeed, let \( L \) be a point of a general fiber, i.e.\ a line bundle \( L \in \Jac^{\chi}(C)\) over a smooth curve \( C \in |2H| \). The tangent space to the fiber is
        \[
            T_L\Jac^\chi(C) = \Ext^{1}_{C} ( L, L ) = \Hcoh ^{1} ( C, \O_C ),
        \] 
        which has dimension \( 4g-3 = \frac{1}{2}\dim M_S(v) \). The Yoneda product factorizes through
        \[\begin{tikzcd}
            {\Ext^{1}_{S} ( L, L ) \wedge \Ext^{1}_{S} ( L, L )} & {\Ext^{2}_{S} ( L, L )} &[-2em] \\
            {\Ext^{1}_{C} ( L, L ) \wedge \Ext^{1}_{C} ( L, L )} & {\Ext^{2}_{C} ( L, L )} &[-2em] {\Hcoh ^{2} ( C, \O_C ) = 0,}
            \arrow["\smile", from=1-1, to=1-2]
            \arrow[hook, from=2-1, to=1-1]
            \arrow["\smile", from=2-1, to=2-2]
            \arrow[from=2-2, to=1-2]
            \arrow["{=}"{marking, allow upside down}, draw=none, from=2-3, to=2-2]
        \end{tikzcd}\]
        hence the smooth fiber \( f^{-1}(C) \) is Lagrangian. 
    \end{proof}


\subsection{Compactified Jacobians}
\label{subsection: compactified Jacobians}

    Let \(\mathcal{C}_{|2H|} \to |2H|\) be the universal curve over the linear system \(|2H|\). We will conflate a point \(b\in|2H|\) with the corresponding curve \(\mathcal{C}_{|2H|,b}\) in \(\mathcal{C}_{|2H|}\). The fiber \( f^{-1}(C) \) of the Beauville--Mukai system \eqref{eq: def of BM system} over \(C\in|2H|\) is identified with the moduli space of pure \(H|_C\)-Gieseker-semistable sheaves on \(C\) with rank 1 and Euler characteristic \(\chi\), up to S-equivalence. We denote it by \(M_C(1,\chi)\). Here the rank is defined through the Hilbert polynomial \cite[Def.~1.2.2]{HuybrechtsLehn-GeometryModuliSpaces-2010}; we discuss this notion further in the next \cref{section: sheaves on ribbons}. 
    
    For example, if \( C\in|2H| \) is smooth \( M_C(1,\chi) \) is the Jacobian variety \(\Jac^{\chi}(C)\) parameterizing line bundles on \(C\) by \cref{ex: torsion-free sheaves on smooth curve}. If \(C\) is reduced then \(M_C(1,\chi)\) contains \(\Jac^{\chi}(C)\) as a dense open subset \cite[Thm.~A]{meloFineCompactifiedJacobians2017}, so it is commonly referred to as \emph{compactified Jacobian}. This terminology is kept in the non-reduced case as well although, as we see in \cref{section: R^top}, line bundles no longer need to be dense and might even not be contained in \(M_C(1,\chi)\).
    
    This identification at the fiber level globalizes to a realization of the Mukai space as the relative moduli parameterizing pure semistable rank 1 sheaves on the fibers of the universal curve \(\mathcal{C}_{|2H|}\to |2H|\): if we denote this space \(\mathcal{M}_{\mathcal{C}_{|2H|}/|2H|}(1,\chi)\), the Beauville--Mukai system then becomes the structure morphism
    \begin{equation}
    \label{eq: BM system as relative compJac}
        \mathcal{M}_{\mathcal{C}_{|2H|}/|2H|}(1,\chi) \to |2H|.
    \end{equation}

    Let 
    \begin{equation}
    \label{eq: relative picard variety}
        \Pic^{0}(\mathcal{C}_{|2H|}/|2H|) \to |2H|
    \end{equation}    
    be the relative Picard variety parameterising line bundles of degree 0 (that is, Euler characteristic \( -4g+4 \)) over the universal curve. It acts by tensorization on the Beauville--Mukai system, 
    \begin{equation}
    \label{eq: action of the relative Pic^0}
        {\Pic^{0}(\mathcal{C}_{|2H|}/|2H|) \times_{|2H|} \mathcal{M}_{\mathcal{C}_{|2H|}/|2H|}(1,\chi)} \to {\mathcal{M}_{\mathcal{C}_{|2H|}/|2H|}(1,\chi)} .
    \end{equation}
    The structural sheaf of the universal curve \( \O_{\mathcal{C}_{|2H|}} \) defines a section \( |2H| \to \mathcal{M}_{\mathcal{C}_{|2H|}/|2H|}(1,-4g+4) \), so acting by tensorization \( \Pic^{0}(\mathcal{C}_{|2H|}/|2H|) \) can be identified with the open subset of \(M_S(0,2H,-4g\\+4)\) consisting of sheaves which are (pushforwards of) line bundles on their Fitting support.

    We conclude this section by introducing a relevant stratification of the base \( |2H| \). Since \(\Pic(S) = \mathbb{Z} H\), all the curves in \( |H| \simeq \mathbb{P}^g \) are integral. Consequently, the elements of \( |2H| \) are of three possible types:
    \begin{enumerate}[label=(\roman*)]
        \item \emph{Integral curves}, which are general in \( |2H| \) and have (arithmetic) genus \(4g-3\);
        \item \emph{Reduced with two irreducible components}, of the form \(C_1+C_2\) with \(C_1\neq C_2\) two elements of \(|H|\), each of arithmetic genus \(g\); 
        \item \emph{Double curves (ribbons)}. These are of the form \(2C\), with \(C\in|H|\), and are endowed with the canonical double structure associated to \(C\subset S\).
    \end{enumerate}

    We stratify \( |2H| \) accordingly: let 
    \[
        \Sigma \colonequals \Sym^2 (|H|) \subset B
    \]
    be the image of the sum map \(|H|\times|H| \to |2H|\), and
    \[
        \Delta \colonequals \Delta_{|H|} \subset \Sym^2(|H|)
    \]
    be the diagonal. Then according to the types enumerated above we have that:
    \begin{enumerate}[label=(\roman*)]
        \item \(|2H| \setminus \Sigma\) is the locus of integral curves;
        \item \(\Sigma \setminus \Delta\) is the locus of reduced curves with two distinct irreducible components;
        \item \(\Delta\) is the locus of non-reduced curves.
    \end{enumerate}

    For future reference, remark that \(\Sigma\setminus\Delta\) has dimension \(2g\) and fundamental group \(\pi_1(\Sigma\setminus\Delta) = \mathbb{Z}/2\mathbb{Z}\), and \(\Delta \simeq |H| \simeq \mathbb{P}^g\).


\subsection{Ngô's Decomposition Theorem}
\label{subsection: Ngo Decomposition Theorem}

    Let \(M\) be a projective variety. We denote \(\Der^\mathrm{b}(M)\) the bounded derived category of constructible sheaves of \(\mathbb{Q}\)-vector spaces, and \(\Perv(M) \subset \Der^\mathrm{b}(M)\) the category of middle-perversity perverse sheaves on \(M\). For a local system \({L}\) defined on an open subset of \(M\), write \( \IC_M({L})\in \Perv(M)\) for the \emph{intersection complex} of \( L \) shifted by \( -\dim M \). With this topological convention on shifts, if \(M\) is smooth then a local system placed in degree 0 is a perverse sheaf. We denote \(\IC_M \colonequals \IC_M(\mathbb{Q}_M) \) for short and
    \[
        \IHcoh^\bullet(M,{L}) \colonequals \Hcoh^\bullet(M,\IC_M({L}))
    \]
    the \emph{intersection cohomology} of \(M\) with coefficients in \(L\). It it is nonzero only if \( \bullet \in [0,2\dim M] \). 
    
    We can refine statements in \(\Perv(M)\) to take into account Hodge structures by using Saito's theory of Hodge modules \cite{Saito-MixedHodgeModules-1990}. More precisely, we work in the bounded derived category \(\Der^\mathrm{b}\MHM(M)\) of mixed Hodge modules on \(M\); there is a forgetful functor 
    \[
        \mathrm{rat}\colon \Der^\mathrm{b}\MHM(M) \to \Der^\mathrm{b}(M),
    \] 
    compatible with six functor formalism, which maps the standard t-structure on \(\Der^\mathrm{b}\MHM(M)\) to the perverse t-structure on \(\Der^\mathrm{b}(M)\). We denote both cohomology functors with respect to these t-structures \( \pervcoh \). In particular, 
    \[
         \mathrm{rat} \colon \MHM(M) \to \Perv(M) 
    \]
    is exact and faithful. We will denote \( [i] \) the shift operator and \((i)\) the Tate twist.
    
    If \(L\) is a polarized variation of pure Hodge structures (VHS) of weight \(w\) defined on some open subset of \(M\) contained in \( M^\mathrm{sm} \), \(\IC_M(L)[\dim M] \in \MHM(M)\) is endowed with the structure of pure Hodge module and \( \IC_M(L) \) has the same weight \(w\) as \( L \). Consequently, the intersection cohomology groups \(\IHcoh^\bullet(M,L)\) are polarizable pure Hodge structures of weight \(w+\bullet\). For example if \(M\) is smooth, \(\IC_M = \mathbb{Q}_M\) is a VHS of weight 0 and we recover the natural Hodge structure on the rational cohomology \(\IHcoh^\bullet(M,\mathbb{Q}) = \Hcoh^\bullet(M,\mathbb{Q})\). 
    
    The simple objects of \(\MHM(M)\) are the \(\IC_Z(L)[\dim Z]\) where \(Z\) is an irreducible subvariety and \(L\) is simple as VHS, defined on some Zariski-open subset of the regular locus of \(Z\).

    In this setting, we have the Hodge module refinement of the classic Decomposition Theorem \cite[Thm.~6.2.5]{BeilinsonBernsteinDeligneEtAl-FaisceauxPervers-2018}.
    
    \begin{theorem}[Decomposition Theorem]
    \label{thm: classic DT}
        Let \(f \colon M \to B\) be a proper morphism. The direct image \( \mathrm{R} f_*\IC_M\) is pure semisimple of weight \(0\), i.e.\
        \[
            \mathrm{R} f_* \IC_M = \bigoplus_{i} \pervcoh^i(\mathrm{R} f_* \IC_M)[-i]
        \]
        splits as the direct sum of its perverse cohomology sheaves and each \(\pervcoh^i(\mathrm{R} f_* \IC_M)\) is the direct sum of simple Hodge modules pure of weight \(i\):
        \begin{equation}
        \label{eq: classic DT}
            \mathrm{R} f_* \IC_M \simeq \bigoplus_{i,\,Z} \IC_Z(L_Z)[-i],
        \end{equation}
        where \(Z\) runs over irreducible subvarieties of \(B\) and \(L_Z\) is a simple VHS on an open subset of \(Z\) of weight \(i\). 
        
        \emph{(Relative Hard Lefschetz)}. If \(f\) is projective, iterated cup product with a relatively ample class \(\omega\in\Hcoh^2(M,\mathbb{Q})\) gives isomorphisms of semisimple pure Hodge modules
        \[
        \label{eq: relative hard Lefschetz}
            \omega^i\smile\, \colon \pervcoh^{-i}(\mathrm{R} f_* \IC_M) \to \pervcoh^i(\mathrm{R} f_* \IC_M)
        \]
         for all \(i\geq0\).
    \end{theorem}

    \begin{proof}
        \cite[Thm.~5.3.1.]{Saito-ModulesHodgePolarisables-1988}. See also \cite[Thm.s~3.2.1 and~3.2.2]{deCataldoMigliorini-DecompositionTheoremTopology-2009}.
    \end{proof}
    
    The closed subsets \(Z\) which appear with nonzero \(L_Z\) are called \emph{supports} of the Decomposition Theorem for \(f\).

    Let \(P\to B\) be a smooth and connected quasiprojective commutative group scheme over \(B\). For any (not necessarily closed) point \(\eta\in B\) we can realize the Chevalley's devissage \cite[Thm.~10.25]{Milne-AlgebraicGroupsTheory-2017} of the fiber \(P_\eta\) over the perfect field \(k(\eta)\):
    \begin{equation}
    \label{eq: Chevalley's devissage}
        0 \to P_\eta^\mathrm{aff} \to P_\eta \to P_\eta^\mathrm{ab} \to 0 ,
    \end{equation}
    where \(P_\eta^\mathrm{aff}\) is the maximal affine subgroup of \(P_\eta\) and \(P_\eta^\mathrm{ab}\) is its maximal abelian quotient. For a closed subset \(Z\) of \(B\) with generic point \(\eta\), set 
    \[
        \delta^\mathrm{aff}(Z) \colonequals \dim (P_{\eta}^\mathrm{aff}/k(\eta)) \qquad\text{and}\qquad \delta^\mathrm{ab}(Z) \colonequals \dim (P_\eta^\mathrm{ab}/k(\eta)) .
    \]
    The devissage at the generic point induces a devissage 
    \(
        0 \to P_{Z^\circ}^\mathrm{aff} \to P_{Z^\circ} \to P_{Z^\circ}^\mathrm{ab} \to 0
    \)
    over an open subset \(Z^\circ\) of \(Z\). Let \(g_{Z^\circ}\colon P_{Z^\circ}^\mathrm{ab} \to {Z^\circ}\) be the induced abelian group scheme. We set 
    \begin{equation}
    \label{eq: loc syst Lambda^i as cohom of ab torsor}
        \Lambda^i_Z \colonequals \mathrm{R}^i g_{Z^\circ *}\mathbb{Q}_{P_{Z^\circ}^\mathrm{ab}} = \bigwedge^i \mathrm{R}^1 g_{Z^\circ *}\mathbb{Q}_{P_{Z^\circ}^\mathrm{ab}} ,
    \end{equation}
    a VHS on \(Z^\circ\) of weight \(i\). For example, \( \Lambda^0_Z = \mathbb{Q}_{Z^\circ} \) and there are isomorphisms \( \Lambda^{\delta^\mathrm{ab}(Z)+i}_Z \simeq \Lambda^{\delta^\mathrm{ab}(Z)-i}_Z (-i) \).

    \begin{definition}[Ngô fibration]
    \label{def: Ngo fibration}
        Let \(f \colon M \to B\) be an equidimensional projective morphism of quasi-projective varieties of relative dimension \(d\). Let \(P \to B\) be a smooth commutative quasi-projective group scheme with \(\dim(P/B) = d\). This data defines a \emph{Ngô fibration} if:
        \begin{itemize}
            \item (\emph{weak abelianity}) there exists an action \(P\times_B M \to M\) over \(B\) with affine stabilizers;
            \item (\emph{\(\delta\)-regularity}) for any subvariety \(Z \subset B\), 
            \(
                \codim_B(Z) \geq \delta^\mathrm{aff}(Z) .
            \)
            \item (\emph{cohomological bound}) \(\tau_{>2d}( \mathrm{R} f_*\IC_M )= 0\), where \(\tau_{>2d}\) denotes the standard truncation functor. 
        \end{itemize}
    \end{definition}

    For Lagrangian fibrations which are also Ngô, we can enrich the statement of \cref{thm: classic DT} as follows.  
    
    \begin{theorem}[Ngô's Decomposition Theorem]
    \label{thm: Ngo DT}
        Let \(f \colon M \to B\) and \(P\times_B M \to M\) be a Lagrangian-Ngô fibration on a symplectic variety \(M\) of dimension \(2d\). Let \(\langle \bullet \rangle = [-2\bullet](-\bullet)\). There is an isomorphism in \(\Der^\mathrm{b}\MHM(B)\):
        \begin{equation}
        \label{eq: Ngo DT}
            \mathrm{R} f_* \IC_M \simeq \bigoplus_{Z} \bigoplus_{i=0}^{2\dim Z} \IC_Z(\Lambda_Z^{i} \otimes L_Z)[-i] \langle \codim_B Z \rangle ,
        \end{equation}
        where the sum runs over closed subsets \(Z\) of \(B\) and \(L_Z\) is a VHS of weight 0 on some dense open subset of \(Z\). 
        
        Moreover, we have: 
        \begin{enumerate}[label=(\roman*)]
            \item \( \dim (Z) = \delta^\mathrm{ab}(Z) \) and  \(\codim_B (Z) = \delta^\mathrm{aff}(Z)\);
            \item \label{item: R^top contains supports of Ngo DT} \( \bigoplus_Z L_Z(-d) \) is a direct summand of \( \mathrm{R}^{2d}f_*\IC_M \);
            \item \label{item: R^top IC is R^top Q} \( \mathrm{R}^{2d}f_*\IC_M \simeq \mathrm{R}^{2d}f_*\mathbb{Q}_M \).
        \end{enumerate}
    \end{theorem}

    \begin{proof}
         This is the formulation of \cite[Thm.~3.8]{MauriMigliorini-HodgetosingularCorrespondenceReduced-2024}.
    \end{proof}

    The complex
    \[
        \mathscr{S}_Z(L_Z) \colonequals \bigoplus_{i=0}^{2\dim Z} \IC_Z(\Lambda_Z^{i} \otimes L_Z)[-i] 
    \]
    is called the \emph{Ngô string} associated to \( Z \). Observe that \ref{item: R^top contains supports of Ngo DT} follows by taking top cohomology of \eqref{eq: Ngo DT}. 
    
    The statement of the theorem allows to simplify the description of \( \mathrm{R}f_*\IC_M \) via the computation of the cohomology of an abelian torsor and an understanding of the direct summands of the top degree higher direct image \(\mathrm{R}^{2d}f_*\mathbb{Q}_M\). By proper base change and \cref{rmk: Lagr fibr is equidim}, \(\mathrm{R}^{2d}f_*\mathbb{Q}_M\) parameterizes the irreducible components of the fibers of \(f\). This motivates the study of the number of irreducible components of the fibers of the Beauville--Mukai system in \cref{section: R^top}.

    \begin{proposition}
        The Beauville--Mukai system \(M_S(v) \to |2H|\), equipped with the action \eqref{eq: action of the relative Pic^0} of \\ \( \Pic^{0}(\mathcal{C}_{|2H|}/|2H|) \), is a Ngô fibration. 
    \end{proposition}

    \begin{proof}
        See \cite[Prop.~3.4.6]{deCataldoRapagnettaSacca-HodgeNumbersOGrady-2021} for the proof when \( g=2 \), which works with no change for any genera. Note that recently de Cataldo, Kim, and Schnell have proven the more general result that any Lagrangian fibration is Ngô \cite[Thm.~A]{deCataldoKimSchnell-MeromorphicGroupActions-2026}.
    \end{proof}


\section{Torsion-free sheaves on ribbons}
\label{section: sheaves on ribbons}

    In this section we give the tools to study sheaves on a double curve embedded in a surface. Let \(C\) be an integral curve on a smooth projective surface \(S\). We do not require \(C\) to be smooth. We generalize matters slightly from the setting of the previous section by not requiring \(S\) to be K3, nor \(C\) to be ample. We consider the canonical double curve structure \(2C\) on \(C\) coming from the embedding in \(S\).
    
    \begin{remark}
        The curves \(C\) and \(2C\) are local complete intersections in \(S\), hence in particular Gorenstein. Their canonical line bundle is well defined through adjunction, even when \(C\) is singular:
        \[
            \omega_{C} = (\omega_S\otimes\O_S(C))|_{C} \qquad \omega_{2C} = (\omega_S\otimes\O_S(2C))|_{2C}.
        \]
        We will formulate duality statements in the derived category of coherent sheaves \(\Der_\mathrm{coh}(2C)\) using the six-functor formalism. Writing \(p\colon 2C \to \Spec(\mathbb{C})\) for the structure morphism, the canonical bundle \( \omega_{2C} \) coincides with the excepitional inverse image \( p^!\O_{\Spec(\mathbb{C})}\). We thus obtain the \emph{Verdier duality functor} \(\mathbb{D}_{2C} = \mathrm{R}\sheafHom_{2C}^\bullet (-,\omega_{2C}) \).
    \end{remark}
    
    Let \(I\) be the ideal sheaf of \(C\) inside \(2C\). Via the standard sequences
    \[
        0 \to \O_S(-2C) \to \O_S \to \O_{2C} \to 0 \qquad 0 \to \O_S(-C) \to \O_S \to \O_{C} \to 0
    \]
    we find that \(I = \O_C(-C) = N_{C/S}^\vee\) is a line bundle on \(C\),
    \begin{equation}
    \label{eq: std sequence for structure sheaf on 2C}
        0 \to I=\O_C(-C) \to \O_{2C} \to \O_C \to 0 .
    \end{equation}
    Naturally, if \(S\) is K3 by adjunction we also get \(I = \omega_C^\vee\). 
    
    We call this double curve structure \emph{ribbon}. Note that often in the literature the name "ribbon" is reserved for when the reduction \( C \) is smooth, but here we will simply assume \( C \) integral with planar singularities. Tools for the study of ribbons when \( C \) is smooth have been introduced amongst others by Drézet \cite{Drezet-FaisceauxCoherentsCourbes-2006,Drezet-FaisceauxSansTorsion-2009}, see also \cite[§ 1]{Savarese-CoherentSheavesPrimitive-2019} for a good summary. We work to generalize some of the techniques introduced in \textit{loc.~cit.}\ to this more general setting.
    
    Since the underlying topological spaces coincide, we do not distinguish between points of \(C\) and those of \(2C\). From \eqref{eq: std sequence for structure sheaf on 2C}, if we let \(\epsilon\) be a local generator of \(\O_C(-C)\), we have 
    \begin{equation}
    \label{eq: local rings of 2C}
        \O_{2C,p} \simeq \O_{C,p}[\epsilon]/\epsilon^2
    \end{equation}
    for any point \(p\). In particular if \(\eta\) is the generic point, \(\O_{2C,\eta} \simeq K(C)[\epsilon]/\epsilon^2\) where \( K(C) = k(\eta)\) is the field of meromorphic functions on \(C\).

\subsection{Torsion and rank}
\label{subsection: torsion and rank}
    
    In this section we work over a projective scheme \(X\). We assume \(X\) to be pure, i.e.\ that it has no embedded point. This is equivalent to \(\O_X\) being a pure coherent sheaf as defined in \cref{subsection: Mukai space}. Let \(X_1,\dots,X_\gamma\) be the irreducible components, all of the same dimension and with generic points \(\eta_1,\dots,\eta_\gamma\). We do not require \(X\) to be reduced. 
    
    We say that a coherent sheaf \(F\) on \(X\) is \emph{torsion-free} if it is pure and has same dimension as \(X\). Equivalently, if \(fs=0\) for \(f\in \O_X\) a nonzerodivisor and \(s\in F\), then \(f=0\). We can reformulate this last condition by saying that the natural map \(F \to F\otimes\sheaf{K}_X\) is injective, where \(\sheaf{K}_X\) is the \emph{sheaf of total fractions} of \(X\) obtained by localizing all nonzerodivisors in \(\O_X\). Thus, another equivalent formulation is: \(F\) is torsion-free iff any morphism \(F \to G\) which induces injections \(F_{\eta_i} \hookrightarrow G_{\eta_i}\) at any generic point \(\eta_i\) is itself injective. We will say that a coherent sheaf is \emph{torsion} if it is supported in dimension \(<\dim X\).
    
    More in general for an arbitrary \(F\) there exists a short exact sequence
    \begin{equation}
    \label{eq: torsion sequence for coh sheaf}
        0 \to \tors(F)\to F \to F^\tf \to 0 ,
    \end{equation}
    where \(\tors(F)\) is the maximal torsion subsheaf of \(F\), and $F^\tf = F/\tors(F)$ is its maximal torsion-free quotient.  

    \begin{example}
    \label{ex: torsion-free sheaves on smooth curve}
        Let \(X\) be a smooth curve. All local rings \(\O_{X,p}\) are principal ideal domains, for any \(p\in X\): by the structure theorem for modules over PID's, any torsion-free sheaf on \(X\) is locally free. If \(T \colonequals \tors(F)\) and \(E\colonequals F^\tf\), one has \(\Ext^1_X(E,T) = \Hcoh^1(X,T\otimes E^\vee) = 0\) since \(E\) is locally free. The torsion sequence splits and \(F \simeq E \oplus T \) is the direct sum of a locally-free sheaf and a torsion one. 
    \end{example}

    \begin{remark}
    \label{rmk: cohomological properties of tf sheaves on curves}
        Consider a sheaf \(F\) on a ribbon \(2C\). Locally at any point \(p\), torsion-freeness is equivalent to \(F_p\) being a maximal Cohen-Macaulay module over \(\O_{2C,p}\) (that is, Cohen--Macaulay of maximal dimension). By the local duality theorem (see \cite[\href{https://stacks.math.columbia.edu/tag/0A81}{Tag 0A81}]{Stacksprojectauthors-StacksProject-} or \cite[Thm.\ 21.21]{Eisenbud-CommutativeAlgebra-1995}) the maximal Cohen--Macaulay condition is equivalent to \(\sheafExt^i_{2C}(F,\omega_{2C}) = 0\) for \(i>0\), which means that the Verdier duality functor can be calculated without derivating: \(\mathbb{D}F = \mathrm{R}^0\sheafHom_{2C}^\bullet(F,\omega_{2C}) = \sheafHom_{2C}(F,\omega_{2C})\). Since \(2C\) is Gorenstein, this is the same as \(\sheafExt^i_{2C}(F,\O_{2C}) = 0\) for \(i>0\) or \(F \simeq F^{\vee\vee}\), i.e.\ torsion-freeness is equivalent ot \(F\) being \emph{reflexive}. 
    \end{remark}
    
    The definition of \emph{rank} of a coherent sheaf \(F\) with same dimension as \(X\) can be given as in the classic case \cite[Def.\ 1.2.2]{HuybrechtsLehn-GeometryModuliSpaces-2010}:
    \[
        \rk(F) = \frac{\mathrm{leading\ coefficient}(P_F(t))}{\mathrm{leading\ coefficient}(P_{\O_X}(t))} ,
    \]
    where \(P_F(t),P_{\O_X}(t)\) denote the Hilbert polynomials. We also consider the broader definition of \emph{generalized rank at a component}:
    \[
        \rank_{X_i}(F) \colonequals \frac{ \operatorname{length}_{\O_{X,\eta_i}}(F_{\eta_i})}{\operatorname{length}_{\O_{X,\eta_i}}(\O_{X,\eta_i})} ,
    \]
    where \(\operatorname{length}_{\O_{X,\eta_i}}\) denotes the length as module over \(\O_{X,\eta_i}\). For example, 
    \[
        \operatorname{length}_{\O_{2C,\eta}}({\O_{2C,\eta}}) = \operatorname{length}_{K(C)[\epsilon]/\epsilon^2}(K(C)[\epsilon]/\epsilon^2) = 2 ,
    \]
    recovers the multiplicity of the curve. 
    
    Both the rank and the generalized rank at a component need not to be integers. If \(X\) is irreducible then the two definitions agree, \(\rank_X(F) = \rk(F)\), and if \(X\) is integral they coincide with the integer \(\dim_{k(\eta)}(F_\eta)\). If \(X\) has multiple components then there the relation to the rank is given by the weighted average
    \begin{equation}
    \label{eq: rk as weighted average of generalized rank}
        \rk(F) = \frac{\sum \rank_{X_i}(F)\deg(X_i^\red)}{\sum \deg(X_i^\red)} .
    \end{equation}
    Here the degree is defined as in \cite[Def.~1.2.11]{HuybrechtsLehn-GeometryModuliSpaces-2010}.

    \begin{definition}
        A torsion-free sheaf \(F\) on \(X\) such that \(F_{\eta_i} \simeq \O_{X,\eta_i}\) for all generic points \(\eta_i\) is called a \emph{generalized line bundle}. 
        
        If \(F_{\eta_i} \simeq \O_{X,\eta_i}^{\oplus r}\) for all \(i\) we talk about a \emph{generalized vector bundle} of rank \(r\). 
    \end{definition}

    \begin{remark}
    \label{rmk: what does rk 1 mean for the curves in B}    
        If \(X\) is integral, all rank 1 torsion-free sheaves are generalized line bundles since \(O_{X,\eta} = K(X)\) is a field. The same holds more generally if \(X\) is reduced and all components have the same degree, by \eqref{eq: rk as weighted average of generalized rank} above. This is true for example for curves of the form \(X=C_1+C_2\) as they appear in \cref{subsection: compactified Jacobians}, since \(\deg C_1 = \deg C_2 = \deg H\).  
    
        If \(X = 2C\) is a ribbon, we see that there are two possibilities for a rank 1 torsion-free sheaf:
        \[
            F_\eta \simeq
            \begin{cases}
                \O_{2C,\eta} = K(C)[\epsilon]/\epsilon^2 \quad \text{or} \\
                \O_{C,\eta}^{\oplus 2} = K(C)^{\oplus2} ,
            \end{cases}
        \]
        so \(F\) is either a generalized line bundle or (the pushforward under \( C \closedhookrightarrow 2C \) of) a generalized vector bundle of rank 2 on \(C\). 
    \end{remark}


\subsection{Canonical filtrations}
    
    Let \(F\) be a coherent sheaf on a ribbon \(2C\). Multiplication by \(I\) identifies a subsheaf
    \(
        IF \subset F 
    \)
    which, since \(I^2 = 0\), is actually defined on \(C\). This gives the \emph{first canonical filtration} of \(F\), following the naming of \cite{Drezet-FaisceauxCoherentsCourbes-2006}. The restriction \(F|_C\) of \(F\) to \(C\) is given by
    \[
        0 \to IF \to F \to F|_C = F/IF \to 0 .
    \]
    Suppose \(F\) is a generalized line bundle on \(2C\). Since \(IF\) is a subsheaf of \( F \) it is torsion-free, and at the generic point \( IF_\eta \simeq \epsilon K(C) \) so it has rank 1. Hence \( IF \) is a generalized line bundle on \(C\). Remark however that \(F|_C\), while having rank 1, needs not be torsion-free.   

    There is another filtration on \(F\) given by the subsheaf \(F^{(1)} = \operatorname{Ann}_F(I) \subset F\) of sections of \(F\) annihilated by \(I\).
    We call this the \emph{second canonical filtration} of \(F\). It is characterized by the fact that \(F^{(1)}\) is the biggest subsheaf of \(F\) supported on \(C\).

    If \(F\) is a generalized line bundle on \(2C\) then \(F^{(1)}\) is a generalized line bundle on \(C\) and the natural inclusion \(IF \subset F^{(1)}\) is an isomorphism at the generic point, thus having torsion quotient.
    
    Tensoring \eqref{eq: std sequence for structure sheaf on 2C} by \(F\) gives
        \begin{equation}
        \label{eq: interpretation of second can filtr as Tor}
            0 = \sheafTor_1^{2C}(F,\O_{2C}) \to \sheafTor_1^{2C}(F,\O_{C}) \to F \otimes I \to F \to F|_{C} \to 0 .
        \end{equation}
    Since \(I\) is defined on \(C\), \(F\otimes I = F|_C\otimes I\). Hence the subsheaf \( F^{(1)} \) of elements of \( F \) killed by multiplication by \( I \) coincides with the preimage of \( \sheafTor_1^{2C}(F,\O_{2C}) \otimes I^{\vee} \) under \( F \twoheadrightarrow F|_C \); that is,
    \begin{equation}
    \label{eq: other interpetation of F^(1)}
        (F^{(1)}/IF)\otimes I = \sheafTor_1^{2C}(F,\O_{C}).
    \end{equation}
    We also get a canonical isomorphism
    \begin{equation}
    \label{eq: relation between the two canonical filtrations}
        (F/F^{(1)})\otimes I = I F .
    \end{equation}
    In particular, if \(F\) is a generalized line bundle on \(2C\) this shows that \(F/F^{(1)}\) is a generalized line bundle on \(C\) and
    \[
        F/F^{(1)} = F|_C^\tf 
    \]
    is the biggest torsion-free quotient of \( F|_C \).
    

\subsection{Constructing generalized line bundles on ribbons}
    
    In this section we see how to construct sheaves on a ribbon \(2C\) as extension data from sheaves on \(C\). Let \(A,B\) be coherent sheaves on \(C\). There is an \emph{ambient space spectral sequence} \cite[Prop.\ 3.2.1]{Mozgovyy-EulerNumberOGradys-2006}
    \[
        \Ext^p_{C}(\sheafTor^{2C}_q(A,\O_C),B) \Rightarrow \Ext^{p+q}_{2C}(A,B).
    \]
    Note that \(\sheafTor^{2C}_1(A,\O_C) = A\otimes I\) by \eqref{eq: other interpetation of F^(1)} as \(A\) is supported on \(C\), and thus we have the associated short exact sequence
    \begin{equation}
    \label{eq: ambient space exact sequence}
        0 \to \Ext^1_C(A,B) \to \Ext^1_{2C}(A,B) \xrightarrow{\partial} \Hom_C(A\otimes I, B) \to \Ext^2_{C}(A,B) \to \Ext^2_{2C}(A,B).
    \end{equation}
    
    The boundary morphism \(\partial\) has the following interpretation \cite[Lem.\ 3.2.3]{Mozgovyy-EulerNumberOGradys-2006}: given 
    \[
        \epsilon = [0 \to B \to F \to A \to 0] \in \Ext^1_{2C}(A,B) ,
    \] 
    the morphism \(\partial(\epsilon) \in \Hom_C(A\otimes I, B)\) is constructed in such a way that the composition
    \[
        F\otimes I \twoheadrightarrow A\otimes I \xrightarrow{\partial(\epsilon)} B \hookrightarrow F
    \]
    coincides with the natural map of multiplication by \(I\) in \(F\).

    \begin{lemma}
    \label{lem: constructing tf sheaves with given first/second canonical filtration}
        Let \(A,B\) be coherent sheaves on \(C\) and \(F\) be a sheaf on \(2C\) given as an extension \(0 \to B \to F \to A \to 0\), with \(\epsilon\) the corresponding class in \(\Ext^1_{2C}(A,B)\). 
        \begin{enumerate}[label=(\roman*)]
            \item We have \(B = IF\) and \(A = F|_C\) if and only if \(\partial(\epsilon)\) is surjective.
            \item We have \(B = F^{(1)}\) and \(A = F/F^{(1)}\) if and only if \(\partial(\epsilon)\) is injective.
        \end{enumerate}
    \end{lemma}

    \begin{proof}
        If \( C \) is smooth, these are {\cite[Lem.\ 3.13 and Prop.\ 3.15]{Drezet-FaisceauxSansTorsion-2009}}. In our case, the proof is straightforward by the interpretation of \(\partial(\epsilon)\).
    \end{proof}

    \begin{lemma}
    \label{lem: detecting torsionfreeness on 2C from canonical sequence}
        Let \(A,B\) be coherent sheaves on \(C\) and \(F\) be a sheaf on \(2C\) given as an extension \(0 \to B \to F \to A \to 0\). If \(A\) and \(B\) are torsion-free then so is \(F\).
    \end{lemma}


    We now give a criterion for establishing when a generalized line bundle on \(2C\) is actually a line bundle, both locally and globally. It partially generalizes \cite[Thm.\ 5.1.3]{Drezet-FaisceauxCoherentsCourbes-2006}, which doesn't account for \(C\) singular. The proof is taken from \cite[Prop.\ 3.2.7]{Mozgovyy-EulerNumberOGradys-2006}, and we include it here for completeness' sake. 

    \begin{lemma}
    \label{lem: criterion for locally freeness}
        Let \(F\) be a generalized line bundle on \(2C\). If \(I_pF_p = F^{(1)}_p\) at a point \(p\in 2C\), then \(F\) is locally free at \(p\). 
        
        In particular if \(IF = F^{(1)}\) globally, then \(F\) is a line bundle on \(2C\).
    \end{lemma}

    \begin{proof}
        Let \( R \colonequals \O_{C,p} \) and \( T \colonequals \O_{S,p} \) be the local rings at \( p \). Denote \( \epsilon \in T \) a local equation for \( C \) in \( S \), \( R = T / \epsilon T \). We will denote also by \( \epsilon \) the class \( \epsilon \bmod \epsilon^2 \) in \( R[\epsilon] \colonequals T / \epsilon^2 T \), and \( I = \epsilon R \subset R[\epsilon] \).  Taking the ambient space spectral sequence for the closed embedding \(\Spec R \hookrightarrow \Spec T\) one gets a short exact sequence as in \eqref{eq: ambient space exact sequence} for two finitely generated \( R \)-modules \(A,B\),
        \begin{equation}
        \label{eq: ambient space exact seqeunce for embedding in the surface}    
            0 \to \Ext^1_R(A,B) \to \Ext^1_{T}(A,B) \xrightarrow{\partial} \Hom_R(A\otimes I, B) \to \Ext^2_{R}(A,B) \to \Ext^2_{T}(A,B),
        \end{equation}
        and actually \( \Ext^1_T(A,B) = \Ext^1_{R[\epsilon]}(A,B) \) since \( \epsilon^2 \) necessarily acts as 0 on an extension of \(A\) by \(B\) as \( T \)-modules. 
        
        Let \( F \) be a generalized line bundle on \( R[\epsilon] \). 
        We set \(A = F/F^{(1)}\), so that \(B = F^{(1)} = \epsilon F = A\otimes I\) by \eqref{eq: relation between the two canonical filtrations} and the first and second canonical exact sequences for \(F\) coincide:
        \begin{equation}
        \label{eq: first can exact seqeunce coincides with second}
            0 \to A\otimes I \to F \to A \to 0 .
        \end{equation}
        By Auslander-Buchsbaum, we may find a resolution of length 1 for \(A\) as \( T \)-module,
        \begin{equation}
        \label{eq: locally free res of length 1 by Auslander-Buchsbaum}
            0 \to T^{\oplus n} \to T^{\oplus n} \to A \to 0.
        \end{equation}
        By tensoring the sequence \(0 \to \epsilon T \to T \to R \to 0\) with \(A\), one has \(\Tor_1^T(A,R) = A\otimes \epsilon T = A \otimes I\) as in \eqref{eq: interpretation of second can filtr as Tor}. 
        
        Now, apply the functors \(\Hom_T(-,A\otimes I)\) and \( - \otimes R\) to \eqref{eq: locally free res of length 1 by Auslander-Buchsbaum} to get exact sequences
        \begin{gather*}
            \Hom_T(T^{\oplus n},A\otimes I) \to \Hom_T(T^{\oplus n}, A\otimes I) \to \Ext^1_T(A,A\otimes I) \to \Ext^1_T(T^{\oplus n},A\otimes I) = 0 ,\\
            \Tor_1^T(T^{\oplus n},\O_C) = 0 \to A \otimes I \xrightarrow{\phi} R^{\oplus n} \to R^{\oplus n} \to A \to 0 .
        \end{gather*}
        Along with \eqref{eq: ambient space exact seqeunce for embedding in the surface}, we may combine them in a commutative diagram
        \[\begin{tikzcd}
        	{\Hom_T(T^{\oplus n},A\otimes I)} & {\Ext^1_T(A,A\otimes I)} & 0\\
        	{\Hom_R(R^{\oplus n},A\otimes I)} & {\Hom_R(A\otimes I, A\otimes I),}
        	\arrow[from=1-1, to=1-2]
        	\arrow[equals, from=1-1, to=2-1]
        	\arrow[from=1-2, to=1-3]
        	\arrow["\partial", from=1-2, to=2-2]
        	\arrow["{-\circ\phi}"', from=2-1, to=2-2]
        \end{tikzcd}\]
        where the top row is exact. Now \(\id_{A\otimes I} = \partial(0 \to A\otimes I \to F \to A \to 0) \in \im (-\circ\phi)\) so \(\phi\) is a split injection. This implies \(A\otimes I \simeq A\) is a free \( R \)-module, so \( A \simeq R \). Local freeness of \(F\) as \( R[\epsilon] \)-module is then immediate from \eqref{eq: first can exact seqeunce coincides with second}, since \( \Ext^1_{R[\epsilon]}(R,R) \simeq R \).
    \end{proof}


\subsection{Embedding in a line bundle}

    In this section, we relate the study of generalized line bundles on a ribbon to actual line bundles; the main result is the following.
    \begin{proposition}
    \label{prop: embedding glb on singular ribbon in a lb}
        Let \(F\) be a generalized line bundle on the ribbon \(2C\). Then there exists a line bundle \(L\) on \(2C\) such that \(F\) embeds in \(L\),
        \[
            0 \to F \to L \to T \to 0 ,
        \]
        with torsion quotient \(T\). 
    \end{proposition}

    Observe that \(T\) must necessarily be torsion, since an embedding \(F \hookrightarrow L\) as above induces an isomorphism at the generic point \(\eta\). We prove this result in two steps: first in the case the reduction \(C\) is smooth and then, via the ``non-reduced normalization'' which we introduce below, obtain the general result for \(C\) singular.
    
    Let \(\nu \colon \tilde C \to C\) be the normalization of \(C\).
    Recall that we can construct it by considering a series of blowups starting from the surface \(S\) containing \(C\): denoting \(\pi \colon \tilde S \to S\) the resulting surface, \(\tilde C\) is the strict transform of \(C\) under \(\pi\). We now equip \(\tilde C\) with the ribbon structure \(2\tilde C\) coming from the embedding \(\tilde C \subset \tilde S\) and we denote again
    \[
    \nu \colon 2\tilde C \to 2C
    \]
    the restriction of \(\pi\). This procedure is not unique as it depends on the choice of blowup \( \tilde S \), but for us simply existence of such a morphism will suffice. We think of \( \nu \) as a ``non-reduced normalization'' of \(2C\), although we will not adopt this improper terminology. It is an affine and birational morphism.

    The inclusion \(\O_{2C} \subset \O_{2 \tilde C}\) induces a short exact sequence of sheaves of units
    \[
        0 \to \O^\times_{2C} \to \O^\times_{2 \tilde C} \to \O^\times_{2 \tilde C} \big/ \O^\times_{2C} \to 0 ,
    \]
    where \(\O^\times_{2 \tilde C} / \O^\times_{2C}\) is 0-dimensional, supported at the singularities. Taking cohomology shows that the pullback map
    \(
    \label{eq: pullback via normalization is surjective on Pic}
        \nu^* \colon \Pic(2C) \to \Pic(2\tilde C)
    \)
    is surjective. 

    \begin{proposition}
    \label{prop: embedding glb on smooth ribbon in a lb}
        Let \(F\) be a generalized line bundle on a ribbon \(2\tilde C\) with smooth reduction. Then there exists a line bundle \( L\) on \(2\tilde C\) in which \(F\) embeds with torsion quotient.
    \end{proposition}

    This is the smooth case of \cref{prop: embedding glb on singular ribbon in a lb}. The proof is due to \cite[Cor.\ 6.5.7]{Drezet-FaisceauxCoherentsCourbes-2006}.

    \begin{proof}
        We can prove the dual statement that every generalized line bundle admits an injection of a line bundle with torsion quotient. Indeed, if this is the case, we can find a short exact sequence
        \[
            0 \to \bar L \to F^\vee \to \bar T \to 0 ,
        \]
        where \(F^\vee = \sheafHom_{2\tilde C}(F,\O_{2\tilde C})\) is the dual of \( F \), \(\bar L\) is a line bundle on \(2 \tilde C\) and \(\bar T\) is torsion. Dualizing we get, by \cref{rmk: cohomological properties of tf sheaves on curves},
        \[
            0 = \bar T ^\vee \to F \to \bar L ^\vee \to \sheafExt^1_{2 \tilde C}(\bar T, \O_{2 \tilde C}) \to \sheafExt^1_{2 \tilde C}(F, \O_{2 \tilde C}) = 0 .
        \]
        The vanishing of \(\bar T ^\vee = \sheafHom_{2C}(\bar T, \O_{2C})\) is because \(\bar T\) is torsion while \(\O_{2C}\) is torsion-free. The sheaf \(T \colonequals \sheafExt^1_{2 \tilde C}(\bar T, \O_{2 \tilde C})\) is torsion, and \(L \colonequals \bar L ^\vee\) is our desired line bundle.
        
        Hence let \( G \) be a rank 1 torsion-free sheaf on \( 2C \). 
        Via \cref{ex: torsion-free sheaves on smooth curve}, we can write \(G|_{\tilde C} \simeq G|_C^\tf \oplus \tors(G|_C) \) with the torsion-free part \(G|_C^\tf = G/G^{(1)}\) being a line bundle on \(\tilde C\). Let \(\bar L\) be the kernel of the induced projection \(G \to \tors(G|_C^\tf)\), so that we have a diagram
        \[\begin{tikzcd}[sep=scriptsize]
        	&& 0 & 0 & \\
        	0 & IG & \bar L & G|_C^\tf & 0 \\
        	0 & IG & G & {G|_C^\tf\oplus \tors(G|_C^\tf)} & 0 \\
        	&& \tors(G|_C^\tf) & \tors(G|_C^\tf) \\
        	&& 0 & 0 ,
        	\arrow[from=1-3, to=2-3]
        	\arrow[from=1-4, to=2-4]
        	\arrow[from=2-1, to=2-2]
        	\arrow[from=2-2, to=2-3]
        	\arrow[equals, from=2-2, to=3-2]
        	\arrow[from=2-3, to=2-4]
        	\arrow[from=2-3, to=3-3]
        	\arrow[from=2-4, to=2-5]
        	\arrow[from=2-4, to=3-4]
        	\arrow[from=3-1, to=3-2]
        	\arrow[from=3-2, to=3-3]
        	\arrow[from=3-3, to=3-4]
        	\arrow[from=3-3, to=4-3]
        	\arrow[from=3-4, to=3-5]
        	\arrow[from=3-4, to=4-4]
        	\arrow[equals, from=4-3, to=4-4]
        	\arrow[from=4-3, to=5-3]
        	\arrow[from=4-4, to=5-4]
        \end{tikzcd}\]
        with exact rows and columns. Being a subsheaf of a torsion-free sheaf on \(2C\), \(\bar L\) is torsion-free and since the quotient \(G/\bar L = \tors(G|_C)\) is torsion, it has rank 1. We need to prove that \(\bar L\) is a line bundle. To do this, we consider the sequence
        \[
            \epsilon = [ 0 \to IG \to \bar L \to G|_C^\tf \to 0 ] \in \Ext^1_{\tilde C}( G|_C^\tf, IG). 
        \]
        The induced map 
        \[
            \partial(\epsilon) \colon G|_C^\tf \otimes I \to IG
        \]
        is precisely the natural isomorphism of \eqref{eq: relation between the two canonical filtrations}, hence \( \bar L^{(1)} = I\bar L = IG \) by \cref{lem: constructing tf sheaves with given first/second canonical filtration}. By \cref{lem: criterion for locally freeness}, \( \bar L \) is a line bundle. 
    \end{proof}

    \begin{proof}[Proof of \cref{prop: embedding glb on singular ribbon in a lb}]
        Consider the pullback of \(F\) along \(\nu\) and mod out torsion to get a generalized line bundle \((\nu^*F)^\tf\) on \(2 \tilde C\). By the previous \cref{prop: embedding glb on smooth ribbon in a lb}, we find a line bundle \(\tilde L\) and an inclusion \((\nu^*F)^\tf \subset \tilde L\). Since \(\nu\) is birational \((\nu^*F)^\tf_\eta = \nu^*F_\eta = F_\eta\), where we identify the generic points of both \(2C\) and \(2\tilde C\), and the morphism obtained through adjunction
        \[
            F \hookrightarrow \nu_*(\nu^*F)^\tf \hookrightarrow \nu_*\tilde L 
        \]
        is injective, because \(F\) is torsion-free. Letting \(L\) be a line bundle on \(2C\) such that \(\tilde L = \nu^*L\), by the projection formula for affine morphism we get 
        \[
            F \subset L \otimes \nu_*\O_{2 \tilde C}.
        \]
        At this point to conclude we need only to prove that \(\nu_*\O_{2 \tilde C}\) embeds in a line bundle. 
        
        It is again a matter of duality. Start with the short exact sequence 
        \[
            0 \to \omega_{2C} \to \nu_*\nu^*\omega_{2C} \to \nu_*\nu^*\omega_{2C}/\omega_{2C} \to 0 .
        \]
        and write \(\nu^*\omega_{2C} = \omega_{2 \tilde C}\otimes \tilde{\mathfrak{c}} \) for some line bundle \(\tilde{\mathfrak{c}}\). Letting \(\mathfrak{c}\) be a line bundle on \(2C\) that pulls back to \(\tilde{\mathfrak{c}}\), the projection formula gives \(\nu_*\nu^*\omega_{2C} = \nu_*\omega_{2 \tilde C}\otimes\mathfrak{c}\). Taking the Verdier dual \(\mathbb{D}_{2 C} = \mathrm{R} \sheafHom^\bullet_{2C}(-,\omega_{2C})\) and using that, since \(\nu\) is proper, \(\mathbb{D}_{2C}\,\nu_* = \nu_* \mathbb{D}_{2\tilde C}\) along with the \cref{rmk: cohomological properties of tf sheaves on curves}:
        \[
            0 = \sheafHom_{2C}(\bar T, \omega_{2C}) \to \nu_*\O_{2\tilde C} \otimes \mathfrak{c}^{-1} \to \O_{2C} \to \sheafExt^1_{2C}(\bar T, \omega_{2C}) \to 0 ,
        \]
        so \(\nu_*\O_{2\tilde C}\) embeds in \(\mathfrak{c}\), concluding the proof. 
    \end{proof}


\section{The top degree higher direct image}
\label{section: R^top}

    We go back to working to the Beauville--Mukai system with Mukai vector \(v = (0,2H,\chi)\),
    \[
        f \colon M_S(v) \to |2H|.
    \]
    We keep the notation \( |2H|\setminus\Sigma , \Sigma\setminus\Delta, \Delta\) for the loci of integral, reduced, and non-reduced curves introduced in \cref{subsection: compactified Jacobians}. The fiber over a curve \(C\in |2H|\) is identified with
    \[
        f^{-1}(C) = M_C(1,\chi) ,
    \]
    the moduli space of S-equivalence classes of semistable torsion-free sheaves of rank 1 and Euler characteristic \(\chi\) on \(C\). 
    
    We outline the strategy, motivated by \nameref{thm: Ngo DT}, that we follow for the statements of this section.
    \begin{itemize}
        \item  A support for the direct image \( \mathrm{R}f_*\IC_M \) is a support of the constructible sheaf \( \mathrm{R}^{8g-6}f_* \IC_M \), by \cref{thm: Ngo DT}~\ref{item: R^top contains supports of Ngo DT};
        \item By \cref{thm: Ngo DT}~\ref{item: R^top IC is R^top Q}, \( \mathrm{R}^{8g-6}f_* \IC_{M_S(v)} \simeq \mathrm{R}^{8g-6}f_* \mathbb{Q}_{M_S(v)} \);
        \item \( f \) is equidimensional by \cref{rmk: Lagr fibr is equidim} so, by proper base change, the stalk \( (\mathrm{R}^{8g-6}f_*\mathbb{Q}_{M_S(v)})_C \\ \simeq \Hcoh^{8g-6}(M_C(1,\chi),\mathbb{Q})\) consists of a copy of \(\mathbb{Q}\) for each irreducible component of the fiber;
        \item By \cite[Thm.~17]{Schwald-FujikiRelationsFibrations-2020} \( M_S^\mathrm{st}(v) \) is dense in every fiber, so the general point of each irreducible component parameterizes a stable sheaf. 
    \end{itemize}  
    
    The results of this section will show that the only possible supports are \( |2H| \), \(\Sigma\), and \(\Delta\). This is well-known over the reduced locus \(|2H|\setminus \Delta\), and we will use the techniques introduced in the previous section to study \(\Delta\). 
    
    \begin{remark}
        In particular, we need to show that no summand is supported on the locus of ribbons with singular reduction. To do this it will be particularly important to study generalized line bundles on such ribbons. It turns out that a generalized line bundle \( F \) on a ribobn \( 2C \) identifies (see the proof of \cref{prop: irred comps of the fibers over non-reduced locus}) a torsion sheaf \( T \) where \( F \) fails to be locally free. One has \( 0 \leq \operatorname{length} (T) < 2g-2 \), where \( g \) is the genus of \( C \). 

        The case \( g=2 \) is treated in \cite[§4]{deCataldoRapagnettaSacca-HodgeNumbersOGrady-2021}. Under this assumption on the genus, a generalized line bundle is either locally free or fails to be locally free at exactly one point. One can then carry out the study of the ambient space spectral sequence \eqref{eq: ambient space exact sequence} by dealing explicitly with all the possible explicit models for generalized line bundles on \( C \), and find that \( M_{2C}(1,\chi) \) has 2 irreducible components. 
        
        This strategy does not generalize immediatley to higher genera, because higher values for \( \operatorname{length}(T) \) produce more complicated local models. However, we are able to avoid this analysis by using a deformation argument (\cref{lem: general glb on ribbon is locally free at the sings}).
    \end{remark}

\subsection{Fibers over integral curves}

    Let \(C\) be an integral curve in \(|2H|\). Every rank 1 torsion-free sheaf is a generalized line bundle. If \(C\) is smooth, by \cref{ex: torsion-free sheaves on smooth curve} all generalized line bundles are actual line bundles so \(M_C(1,\chi)\) is just the regular Jacobian variety \(\Jac^\chi(C)\) parameterizing line bundles with Euler characteristic \(\chi\) on \(C\), which is in particular irreducible. 
    
    If \(C\) is singular, but still integral, then it is a classical result \cite{AltmanIarrobinoKleiman-IrreducibilityCompactifiedJacobian-1977, Rego-CompactifiedJacobian-1980} that the Jacobian variety \(\Jac^\chi(C)\) is dense inside \(M_C(1,\chi)\), which is why it is more commonly referred to as \emph{compactified Jacobian}. Since \(\Jac^\chi(C)\) is irreducible in this case as well, we can sum everything up in:

    \begin{proposition}
    \label{prop: irred comps of the fibers over the integral locus}
        For \(C\in B\setminus\Sigma\), the fiber \(M_C(1,\chi)\) is irreducible. The Jacobian variety \(\Jac^\chi(C)\) parameterizing line bundles on \(C\) is dense in \(M_C(1,\chi)\). 
    \end{proposition}


\subsection{Fibers over reduced, non-integral curves}

    A curve in \(\Sigma\setminus\Delta\) is of the form \(C=C_1+C_2\), for two distinct curves \(C_1,C_2\in |H|\). In this case, the rank 1 condition means having rank 1 at each component, see \cref{rmk: what does rk 1 mean for the curves in B}. Thus the fiber \(M_C(1,\chi)\) parameterizes semistable generalized line bundles on \(C\). 

    \begin{proposition}
    \label{prop: irred comps of the fibers over the red non-irred locus}
        For \(C=C_1+C_2\in\Sigma\setminus\Delta\), the number of irreducible components of \(M_C(1,\chi)\) is \(2g-2\) if \(\chi\) is odd and \(2g-3\) if \(\chi\) is even.
        
        More precisely, we can index the irreducible components \(M_C(\chi_1,\chi_2)\) by pairs of integers \((\chi_1,\chi_2)\) satisfying 
        \begin{equation}
        \label{eq: conditions on multichi for stable line bundles on reduced non-irred curve}
        \begin{cases}
            \chi < 2\chi_1 \\
            \chi < 2\chi_2 \\
            \chi_1 + \chi_2 = \chi +2g-2 
        \end{cases}.
        \end{equation}
        If we let \(\Jac^{\chi_1,\chi_2}(C)\) be the locus parameterizing stable line bundles \(F\) with \(\chi(F|_{C_i}) = \chi_i\), then \(M_C(\chi_1,\chi_2)\) is the closure \(\overline{\Jac^{\chi_1,\chi_2}(C)}\). 
    \end{proposition}

    We can enumerate the pairs \((\chi_1,\chi_2)\) satisfying \eqref{eq: conditions on multichi for stable line bundles on reduced non-irred curve} by 
    \[
        \chi_1 = \frac{\chi}{2} +g-1+d, \qquad \chi_2 = \frac{\chi}{2} +g-1-d,
    \]
    where \(d\) varies in the open interval \((-g+1,g-1)\) and is an integer if \(\chi\) is even or of the form \(\frac{1}{2}+\mathrm{integer}\) if \(\chi\) is odd.
    
    \begin{proof}
        By \cite[Thm.~A]{meloFineCompactifiedJacobians2017}, the locus of \(M_C(1,\chi)\) parameterizing stable line bundles is dense. 
        This leaves us with dealing with the stability of a line bundle \(F\) on \(C\). Let \(\chi_i = \chi(F|_{C_i})\). The only subcurves of \(C = C_1 + C_2\) are the components \(C_i\), so by \eqref{eq: (semi-)stability for 1 dim sheaves} we see that \(F\) is stable iff \(\frac{\chi}{2} < \chi_i\). 
        
        We also have a short exact sequence 
        \begin{equation}
        \label{eq: ses of restriction to components}
            0 \to F \to F|_{C_1}\oplus F|_{C_2} \to \bar T \to 0 ,
        \end{equation}
        where \(\bar T\) is a torsion sheaf on \(C\) supported at the points of intersection between \(C_1\) and \(C_2\). The global sections \(h^0(C,\bar T)\) are given by the intersection product \(C_1\cdot C_2 = H^2 = 2g-2\). Hence we get \(\chi_1 + \chi_2 = \chi + 2g-2\).
        
        This shows that the conditions of the statement are necessary; we now give the converse, i.e.\ that a pair of integers \((\chi_1,\chi_2)\) satisfying \eqref{eq: conditions on multichi for stable line bundles on reduced non-irred curve} defines an irreducible component of \( M_C(1,\chi) \). Setting \( F = \O_C \) in \eqref{eq: ses of restriction to components} and taking units, we obtain
        \[
            1 \to \O_{C}^\times \to \O_{C_1}^\times \times \O_{C_2}^\times \to (\O_{C_1}^\times \times \O_{C_2}^\times)/ \O_{C}^\times \to 1 .
        \]
        As a side remark, note that this sequence is also induced by the partial normalization \(C_1 \amalg C_2 \to C\). Taking cohomology yields
        \[
             1 \to \mathbb{C}^\times \to (\mathbb{C}^\times)^2 \to \Hcoh^0(C, (\O_{C_1}^\times \times \O_{C_2}^\times)/ \O_{C}^\times ) \to \Jac^{\chi_1,\chi_2}(C) \to \Jac^{\chi_1}(C_1) \times \Jac^{\chi_2}(C_2) \to 1 ,
        \]
        and \(\Hcoh^0(C,(\O_{C_1}^\times \times \O_{C_2}^\times)/ \O_{C}^\times)\) is an affine group scheme of dimension \(2g-2\). This presents \(\Jac^{\chi_1,\chi_2}(C)\) as an extension of the \(2g\)-dimensional variety \(\Jac^{\chi_1}(C_1) \times \Jac^{\chi_2}(C_2)\) via a (\(2g-3\))-dimensional affine scheme. Thus \(\Jac^{\chi_1,\chi_2}(C)\) is irreducible and has dimension \(4g-3\), so its closure defines an irreducible component \(M_C(\chi_1,\chi_2)\) of \(M_C(\chi)\). Remark that, if \(C_1\) and \(C_2\) are smooth, this same construction also gives the Chevalley's devissage \eqref{eq: Chevalley's devissage} for \(\Pic^0 (C)\).
    \end{proof}


\subsection{Fibers over non-reduced curves}

    We are now left with studying the locus \(\Delta\subset |2H|\) consisting of ribbons of the form \(2C\) for \(C\in |H|\). Unlike the previous two cases, here the locus parameterizing line bundles no longer needs to be dense in \(M_{2C}(1,\chi)\) and indeed it is even empty for \(\chi\) odd. However, \(M_{2C}(1,\chi)\) is still often improperly referred to as compactified Jacobian.

    Let \(F\) be a semistable torsion-free sheaf on \(2C\) of rank 1, and let \(\eta\) be the generic point. \cref{rmk: what does rk 1 mean for the curves in B} tells us that
    \[
            F_\eta \simeq
            \begin{cases}
                \O_{C,\eta}^{\oplus 2} \quad \text{or} \\
                \O_{2C,\eta} ,
            \end{cases}
    \]
    i.e.\ \(F\) is either a generalized line bundle on \(2C\) or (the pushforward of) a generalized vector bundle of rank 2 on the reduction \(C\). The sheaves of the latter form are parameterized by the moduli space \(M_C(2,\chi)\). We partition \(M_{2C}(1,\chi)\) accordingly:
    \[
        M_{2C}(1,\chi) = M_C(2,\chi) \cup M_{2C}^\mathrm{glb}(\chi) .
    \] 
    where \(M_{2C}^\mathrm{glb}(\chi)\) is the subscheme of semistable generalized line bundles on \(2C\), with reduced induced structure. 
    
    Study of \(M_C(2,\chi)\) is carried out in \cite{Rego-CompactificationSpaceVector-1982}: this is an irreducible variety containing the moduli of stable vector bundles as a dense open subset, of dimension \(\dim M_C(2,\chi) = 4g-3\). It thus constitutes an irreducible component of \(M_{2C}(1,\chi)\). The rest of the section is devoted to understanding the irreducible components of \(M_{2C}^\mathrm{glb}(\chi)\). 
    
    The following lemma simplifies the study of \(M_{2C}^\mathrm{glb}(\chi)\) by ensuring that we can deform a stable generalized line bundle \(F\) to one which is locally free at the singular points of the reduction of the ribbon, that is
    \[
        F_p \simeq \O_{2C,p}
    \]
    for any singular point \(p \in C\).

    \begin{lemma}
    \label{lem: general glb on ribbon is locally free at the sings}
        Let \(F\) be a stable generalized line bundle on \(2C\) with Euler characteristic \(\chi\). Suppose that \(F\) is not locally free at any of the singular points of \(C\). Then \(F\) is not general in \(M_{2C}^\mathrm{glb}(\chi)\). 
    \end{lemma}

    \begin{proof}
        By \cref{prop: embedding glb on singular ribbon in a lb}, we can embed \(F\) in a line bundle \(L\) on \(2C\) with torsion quotient \(T\), 
        \[
            0 \to F \to L \to T \to 0.
        \]
        Let \(m = \dim \Hcoh^0(2C,T)\). The torsion sheaf \(T\) is the quotient of a line bundle, so it can be identified with a point \(J_T\) of the Hilbert scheme \(\Hilb^m(2C)\) of ideals of colength \(d\) of \( \O_{2C} \), and \(F\simeq L\otimes J_T\).
        
        Remark that since \(2C\) is not reduced, the Hilbert scheme \(\Hilb^m(2C)\) needs not to be reduced nor irreducible. However, \(\Hilb^m(2C)\) is defined as the zero locus of a vector bundle of rank \(m\) on the smooth scheme \(\Hilb^m(S)\) \cite[Prop.~(4)]{AltmanIarrobinoKleiman-IrreducibilityCompactifiedJacobian-1977}. Thus all of its irreducible components have dimension at least \(m\). By Iarrobino's calculation of the dimension of the punctual Hilbert scheme \cite{Iarrobino-PunctualHilbertSchemes-1972},
        \[
            \dim \Hilb^m_0(\mathbb{C}[[x,y]]) \leq m-1,
        \]
        no component of \( \Hilb^m(2C) \) can entirely be contained in the clous of sheaves whose support contains at least a singular point. This argument is also detailed in \cite[Thm.~1.1]{Luan-IrreducibleComponentsHilbert-2023}. 
        
        This means that
        \[
            \Hilb^m(2C_\mathrm{sm}) \subset \Hilb^m(2C)
        \]
        is dense, where \(2C_\mathrm{sm}\) denotes the open subscheme of the ribbon consisting of points which are nonsingular for \( C \). Even more explicitly, there exists a family 
        \[
            0 \to J_\sheaf{T} \to \O_{2C\otimes\mathbb{C} [[t]] } \to \sheaf{T} \to 0
        \] 
        on \(2C\otimes\mathbb{C} [[ t ]]\), flat over \(\mathbb{C} [[t]]\), that restricts to \(T\) over the central fiber \(t=0\) and to a 0-dimensional subscheme of the generic fiber \(2C\otimes\mathbb{C} ((t)) \) supported outside the singular points. Tensoring this sequence with \(L\) gives a deformation \(\sheaf{F} = J_\mathcal{T}\otimes L\) of \(F\). It is a deformation into stable sheaves because stability is an open condition, and it shows that \(F\) is not general.
    \end{proof}

    With this lemma, the argument becomes essentially identical to the smooth case presented in \cite[Thm.~3.2]{DonagiEinLazarsfeld-NilpotentConesSheaves-1997} or \cite[Thm.~B]{SavareseViviani-ModuliSheavesRibbons-2025}.

    \begin{proposition}
    \label{prop: irred comps of the fibers over non-reduced locus}
        For \(2C\in \Delta\), where \(C\in |H|\), the fiber \(M_{2C}(1,\chi)\) has \(g\) irreducible components. 
        
        More precisely, the irreducible components \(M_{2C}^\mathrm{glb}(\chi,d)\) of the locus of semistable generalized line bundles \(M_{2C}^\mathrm{glb}(\chi)\) are indexed by integers \(d\) satisfying 
        \begin{equation}
        \label{eq: conditions on degree for stable generalized line bundle on double curve}
            0 \leq d < 2g-2 , \qquad d \equiv \chi \mod 2 , 
        \end{equation}
        and the decomposition of \(M_{2C}(1,\chi)\) into irreducible components is
        \[
            M_{2C}(1,\chi) = M_C(2,\chi) \cup \bigcup_{\substack{0\leq d < 2g-2 \\ d \equiv \chi \mod 2}} M_{2C}^\mathrm{glb}(\chi,d).
        \]
        Let \(M_{2C}^\mathrm{glb}(\chi,d)^\circ\) be the locus of stable generalized line bundles \(F\) which are locally free at the singularities of \( C \) with \(\Hcoh^0(C,F^{(1)}/IF) = d\). Then \(M_{2C}^\mathrm{glb}(\chi,d) = \overline{M_{2C}^\mathrm{glb}(\chi,d)^\circ}\). 
        
    \end{proposition}

    \begin{proof}
        By the above \cref{lem: general glb on ribbon is locally free at the sings}, we are left with understanding the components of the locus of stable generalized line bundles which are locally free at the singularities of \(2C\). 
        
        Let \(I\) be the ideal sheaf of \(C\) inside \(2C\), and \(F\) be a stable generalized line bundle. The first and second canonical exact sequence for \(F\) fit into the following diagram:
        \[\begin{tikzcd}[row sep=small, column sep=small]
        	&&& 0 & \\
        	& 0 && {F^{(1)}/IF} \\
        	0 & IF & F & {F|_C} & 0 \\
        	0 & {F^{(1)}} & F & {F|_C^\tf} & 0, \\
        	& {F^{(1)}/IF} && 0 \\
        	& 0 
        	\arrow[from=1-4, to=2-4]
        	\arrow[from=2-2, to=3-2]
        	\arrow[from=2-4, to=3-4]
        	\arrow[from=3-1, to=3-2]
        	\arrow[from=3-2, to=3-3]
        	\arrow[from=3-2, to=4-2]
        	\arrow[from=3-3, to=3-4]
        	\arrow[equals, from=3-3, to=4-3]
        	\arrow[from=3-4, to=3-5]
        	\arrow[from=3-4, to=4-4]
        	\arrow[from=4-1, to=4-2]
        	\arrow[from=4-2, to=4-3]
        	\arrow[from=4-2, to=5-2]
        	\arrow[from=4-3, to=4-4]
        	\arrow[from=4-4, to=4-5]
        	\arrow[from=4-4, to=5-4]
        	\arrow[from=5-2, to=6-2]
        \end{tikzcd}\]
        with exact rows and columns. Set \(d = \Hcoh^0(C,F^{(1)}/IF)\geq 0\). By \eqref{eq: relation between the two canonical filtrations} \(\chi(IF) = \chi(F|_C^\tf\otimes I) = \chi(F|_C^\tf) -2g+2\) and the diagram above gives
        \[
            \chi = \chi(F) = \chi(F|_C^\tf) + \chi(F^{(1)}) = \chi(F|_C^\tf) + \chi(IF) +\chi(F^{(1)}/IF) = 2\chi(F|_C^\tf) -2g+2 +d ,
        \]
        which shows \(d \equiv \chi \mod 2\), and by stability \(\chi<2\chi(F|_C^\tf)\) so \(d < 2g-2\). Thus the conditions \eqref{eq: conditions on degree for stable generalized line bundle on double curve} are, at least, necessary.

        Now suppose \(F\) is locally free at the singularities of \(C\). Then \(IF\), \(F^{(1)}\) and \(F/F^{(1)}\) are all line bundles. Setting \(A \colonequals F/F^{(1)} = F|_C^\tf, B \colonequals F^{(1)}\), we get \(IF \simeq A\otimes I \). The torsion sheaf \(F^{(1)}/IF\) is supported on \(C_\mathrm{sm}\) and is the quotient of a line bundle, so it can be identified with a point of \(\Hilb^d(C_\mathrm{sm}) = C_\mathrm{sm}^{(d)}\). The corresponding ideal is a line bundle \(\O_{C}(-D)\), for \(D\) is a Cartier divisor on \(C_\mathrm{sm}\). Tensoring \(\O_{C}(-D) \subset \O_C\) with \(B\), one identifies \(B(-D) \subset B\) with the canonical injection \(A\otimes I \hookrightarrow B\), so
        \[
            B \simeq A(D) \otimes I .
        \]
        The assignment \(F \mapsto (A,D)\) can be done flatly in families. Indeed, let \(T\) be a parameter scheme, \(\sheaf{F}\) on \(2C\times T\) be a \(T\)-flat family of generalized line bundles which are locally free at the singularities of \(2C\). Denoting \(\sheaf{I}\) the pullback of \(I\) to \(2C\times T\), the naturally defined \(\sheaf F ^{(1)}\), \(\sheaf I \sheaf F\) are \(T\)-flat families of line bundles and \(\O_\sheaf D = \sheaf F ^{(1)} / \sheaf I \sheaf F\) is \(T\)-flat as well. Hence we get a well-defined morphism
        \begin{align*}
            M_{2C}^\mathrm{glb}(\chi,d)^\circ &\to \Jac^{g-1+(\chi-d)/2}(C) \times C_\sm^{(d)} \\
            F &\mapsto (A,D) .
        \end{align*}
        We study the fibers of this morphism to show that \(M_{2C}^\mathrm{glb}(\chi,d)^\circ\) is irreducible and has dimension \(4g-3\), finishing the proof. Fix a pair \((A,D)\in \Jac^{g-1+(\chi-d)/2}(C) \times C_\sm^{(d)}\) and set \(B = A(D)\otimes I\). We can rewrite exact sequence \eqref{eq: ambient space exact sequence} as 
        \[
            0 \to \Hcoh^1(C,I(D)) =\Ext^1_C(A,B) \to \Ext^1_{2C}(A,B) \xrightarrow{\partial} \Hcoh^0(C,\O_C(D)) \to 0 = \Hcoh^2(C,I(D)) . 
        \]
        Seen as a point of the Hilbert scheme, \(D\) comes along with an inclusion of the ideal \(\O_C(-D)\subset\O_C\) defined up to multiplication by \(\mathbb{C}^\times\), i.e. a point \(l\in \mathbb{P}\Hcoh^0(C,\O_C(D))\). Consider the induced map
        \[
            \partial \colon \mathbb{P}\Ext^1_{2C}(A,B)\setminus \mathbb{P}\Ext^1_{C}(A,B) \to \mathbb{P}\Hcoh^0(C,\O_C(D)) ,
        \]
        then, by \cref{lem: constructing tf sheaves with given first/second canonical filtration}, the points in \(\mathbb{P}\Ext^1_{2C}(A,B)\setminus \mathbb{P}\Ext^1_{C}(A,B)\) which are mapped to \(l\) by \(\partial\) correspond precisely to isomorphism classes of sheaves \(F\) on \(2C\) such that \(F|_C^\tf \simeq A\), \(F^{(1)} \simeq B\) and \(F^{(1)}/IF \simeq \O_D\). Furthermore, a sheaf \(F\) obtained this way is torsion-free by \cref{lem: detecting torsionfreeness on 2C from canonical sequence} and locally free at the singularities by \cref{lem: criterion for locally freeness}. The only proper torsion-free quotient is \( F^{(1)} \), so by \eqref{eq: (semi-)stability for 1 dim sheaves} \( F \) is stable. Now, \(\partial^{-1}(l)\) is an affine space for the vector space \(\Ext_C^1(A,B) = \Hcoh^1(C,I(D))\) which by Riemann--Roch has dimension
        \[
            \hcoh^1(C,I(D)) = -\chi(C,\omega_C^{-1}(D)) = -(-2g-2+d+1-g) = 3g-3-d .
        \]
        This shows that the map \(M_{2C}^\mathrm{glb}(\chi,d)^\circ \to \Jac^{g-1+(\chi-d)/2}(C) \times C_\sm^{(d)}\) is surjective. Even more, it presents \(M_{2C}^\mathrm{glb}(\chi,d)^\circ\) as an affine bundle of rank \(3g-3-d\) over the variety \(\Jac^{g-1+(\chi-d)/2}(C) \times C_\sm^{(d)}\). Since \(\Jac^{g-1+(\chi-d)/2}(C) \) and \(C_\sm^{(d)}\) are irreducible of dimension \(g\) and \(d\) respectively, \(M_{2C}^\mathrm{glb}(\chi,d)^\circ\) is irreducible of dimension \(4g-3\).
    \end{proof}


\subsection{Monodromy on the irreducible components}

    At this point, describing \(\mathrm{R}^{8g-6}f_*\mathbb{Q}_{M_S(v)}\) reduces to understanding the monodromy action on irreducible components of the fibers. We adopt, from here on for the rest of the paper, the following notation to distinguish between the \(\chi\) even and \(\chi\) odd case.
    \begin{notation}
    \label{notation: Le Potier mph for BM mult 2 with chi odd or even}
        We denote the Beauville--Mukai system \(f \colon M_S(v) \to |2H|\) with Mukai vector \(v = (0,2H,\chi)\) by
        \begin{gather*}
            n \colon N \to B \qquad \text{if \(\chi\) is \emph{odd},} \\
            m \colon M \to B \qquad \text{if \(\chi\) is \emph{even},} 
        \end{gather*}
        where \( B \colonequals |2H| \) denotes the common base. 
        The dependance on \(\chi\) is not explicit in the notation for \(m, n\); however, all of the statements that follow depend only on its parity, so no ambiguity will arise. 
    \end{notation}

    The computations of the previous sections and proper base change show that, according to the stratification \(\Delta \subset \Sigma \subset B\), we have:
    
    \begin{itemize}
        \item \((\mathrm{R}^{8g-6}n_*\mathbb{Q}_N)|_{B\setminus\Sigma}\) and \((\mathrm{R}^{8g-6}m_*\mathbb{Q}_M)|_{B\setminus\Sigma}\)  are local systems of rank 1 (\cref{prop: irred comps of the fibers over the integral locus});
        
        \item \((\mathrm{R}^{8g-6}n_*\mathbb{Q}_N)|_{\Sigma\setminus\Delta}\) is a local system of rank \(2g-2\) and \((\mathrm{R}^{8g-6}m_*\mathbb{Q}_M)|_{\Sigma\setminus\Delta}\) is a local system of rank \(2g-3\) (\cref{prop: irred comps of the fibers over the red non-irred locus});
        
        \item \((\mathrm{R}^{8g-6}n_*\mathbb{Q}_N)|_{B\setminus\Sigma}\) and \((\mathrm{R}^{8g-6}m_*\mathbb{Q}_M)|_{B\setminus\Sigma}\) are local systems of rank \(g\) (\cref{prop: irred comps of the fibers over non-reduced locus}).
        
    \end{itemize}
    
    To precisely identify these local systems, we have to understand the monodromy action of the fundamental group of the respective base \(B\setminus\Sigma\), \(\Sigma\setminus\Delta\) or \(\Delta\). These actions permute the irreducible components of the fibers of \(m\) or \(n\), and their \(\mathbb{Q}\)-linearizations will give us the precise form of the local systems listed above.

    \begin{proposition}
    \label{prop: Rtop over the integral locus }
        Over the integral locus \(B\setminus \Sigma\),
        \[
            (\mathrm{R}^{8g-6}n_* \mathbb{Q})|_{B\setminus\Sigma} \ \simeq\ \mathbb{Q}_{B\setminus\Sigma} (-4g+3) \qquad \text{and} \qquad (\mathrm{R}^{8g-6}m_* \mathbb{Q})|_{B\setminus\Sigma} \ \simeq\  \mathbb{Q}_{B\setminus\Sigma} (-4g+3) .
        \]
        The base changes \(N_{B\setminus\Sigma}\) and \(M_{B\setminus\Sigma}\) are irreducible.
    \end{proposition}

    \begin{proof}
        The Tate twist appears on the right hand sides simply because \(\mathrm{R}^{8g-6} n_*\mathbb{Q}\), \(\mathrm{R}^{8g-6} m_*\mathbb{Q}\) are pure VHS of Hodge-tate type and weight \(8g-6\). 
        Each fiber \(m^{-1}(C)\), \(n^{-1}(C)\) is irreducible by \cref{prop: irred comps of the fibers over the integral locus} since \(C \in B\setminus\Sigma\) is integral, and the monodromy action of \(\pi_1(B\setminus\Sigma)\) must preserve the fundamental class of the fiber. If \(g>2\), this also trivially follows also from the fact that the codimension of \(\Sigma\) in \(B\) is \((4g-3)-2g = 2g-3 >1\) so \(\pi_1(B\setminus\Sigma) = 1\).
    \end{proof}

    \begin{proposition}
    \label{prop: Rtop over the red non-irred locus}
        Recall that the fundamental group of the reduced, non-integral locus \(\Sigma\setminus\Delta\) is \(\pi_1(\Sigma\setminus\Delta) = \mathbb{Z}/2\mathbb{Z}\). Let \(\mathscr{L}_{\Sigma\setminus\Delta}\) be the rank 1 local system with monodromy \(-1\) on \(\Sigma\setminus\Delta\). Then
        \[
            (\mathrm{R}^{8g-6}n_* \mathbb{Q})|_{\Sigma\setminus\Delta} \ \simeq \ ( \mathbb{Q}_{\Sigma\setminus\Delta}^{\oplus g-1} \oplus \mathscr{L}_{\Sigma\setminus\Delta}^{\oplus g-1} ) (-4g+3)  ,
        \]
        while
        \[
            (\mathrm{R}^{8g-6}m_* \mathbb{Q})|_{\Sigma\setminus\Delta} \ \simeq \ ( \mathbb{Q}_{\Sigma\setminus\Delta}^{\oplus g-1} \oplus \mathscr{L}_{\Sigma\setminus\Delta}^{\oplus g-2} ) (-4g+3) .
        \]
        In both cases, \(N_{B\setminus\Sigma}\) and \(M_{B\setminus\Sigma}\) have \(g-1\) irreducible components. 
    \end{proposition}

    \begin{proof}
        Let \(C=C_1+C_2 \in \Sigma\setminus\Delta\) be a base point. The monodromy action of the only non-trivial loop based at \(C\) on the universal curve over \(\Sigma\setminus\Delta\) swaps the two components \(C_i\) of \(C\). 
        Labeling the components of \(m^{-1}(C)\), \(n^{-1}(C)\) by pairs \((\chi_1,\chi_2)\) as in \cref{prop: irred comps of the fibers over the red non-irred locus}, we see that the induced action has the effect of swapping \(\chi_1\) with \(\chi_2\). Thus in the basis of the fundamental classes of the irreducible components of the fibers of \( n \) or \( m \), the monodromy of \((\mathrm{R}^{8g-6}n_* \mathbb{Q})|_{\Sigma\setminus\Delta}\) and \((\mathrm{R}^{8g-6}m_* \mathbb{Q})|_{\Sigma\setminus\Delta}\) can be represented by the antidiagonal matrix
        \[
            \begin{pmatrix}
                0 & & 1 \\
                 & \iddots &  \\[0.5em]
                1 & & 0
            \end{pmatrix},
        \]
        of size \(2g-2\) or \(2g-3\) respectively. Taking the irreducible decomposition of the representation yields the result.
    \end{proof}

    \begin{proposition}
    \label{prop: Rtop over the non red locus}
        Over the non-reduced locus, \(M_\Delta\) and \(N_\Delta\) consist of \(g\) irreducible components; 
        \[
            (\mathrm{R}^{8g-6}n_* \mathbb{Q})|_{\Delta} \ \simeq\  \mathbb{Q}_\Delta^{\oplus g} (-4g+3) \qquad \text{and} \qquad (\mathrm{R}^{8g-6}m_* \mathbb{Q})|_{\Delta} \ \simeq\  \mathbb{Q}_\Delta^{\oplus g} (-4g+3) .
        \]
        
    \end{proposition}

    \begin{proof}
        It immediately follows from the fact that \(\Delta \simeq \mathbb{P}^g\) is simply connected. Another way to observe it is that, for a generalized line bundle \(F\) on \(2C\), the associated integer \(d\) introduced in the proof of \cref{prop: irred comps of the fibers over non-reduced locus} varies continuously along the lift of a loop in \(\Delta\) with basepoint \(2C\), and so it is constant.
    \end{proof}


\section{Computation of the Ngô strings}

    We first introduce the relevant strings which will appear in our studies of the Ngô Decomposition theorems. We keep \cref{notation: Le Potier mph for BM mult 2 with chi odd or even} for the Beauville--Mukai system with \( \chi \) odd or even. 
    
    Let \(B^\circ \subset B \setminus \Sigma \) be the locus of smooth curves; \(\Sigma^\circ \subset \Sigma\setminus\Delta\) be the locus of curves with two smooth irreducible components; let \(\Delta^\circ \subset \Delta\) be the locus of ribbons with smooth reduction. We let \(\mathcal{C}_{B^\circ}\), \(\mathcal{C}_{\Sigma^\circ}\), \(\mathcal{C}_{\Delta^\circ}\) be the universal curves. Denote \(\hat{\mathcal{C}}_{\Sigma^\circ}\) be the relative normalization of \(\mathcal{C}_{\Sigma^\circ}\): the fiber above a curve \(C_1+C_2 \in \Sigma^\circ\) is the disjoint union of the two components, but the total space is connected due to the monodromy action that swaps \(C_1\) with \(C_2\). Let \(\mathcal{C}_{\Delta^\circ}^\red\) be the relative reduction of \(\mathcal{C}_{\Delta^\circ}\); equivalently this is just the universal family \(\mathcal{C}_{|H|^\circ}\) over the locus of smooth curves \(|H|^\circ \subset |H|\). 
    
    The relative \(\Pic^0\) realizes the abelian part of Chevalley's devissage \eqref{eq: Chevalley's devissage} for \(P \colonequals \Pic^0({\mathcal{C}_{B}/B})\):
    \[
        P_{B^\circ}^\mathrm{ab} = P_{B^\circ} = \Pic^0({\mathcal{C}_{B^\circ}/B^\circ})
        \qquad 
        P_{\Sigma^\circ}^\mathrm{ab} = \Pic^0({\hat{\mathcal{C}}_{\Sigma^\circ}/\Sigma^\circ})
        \qquad 
        P_{\Delta^\circ}^\mathrm{ab} = \Pic^0({\mathcal{C}^\red_{\Delta^\circ}/\Delta^\circ}) ,
    \]
    so we let \(\Lambda^i_B, \Lambda^i_\Sigma, \Lambda^i_\Delta\) be the relative cohomology of these abelian torsors as in \eqref{eq: loc syst Lambda^i as cohom of ab torsor}. Mind that, despite the notation, these are actually VHS on \(B^\circ,\Sigma^\circ,\Delta^\circ\) respectively, and not on the whole \(B,\Sigma,\Delta\).

    Finally, we can introduce the relevant Ngô strings:
    \begin{align*}
        \mathscr{S}_B &\colonequals \bigoplus_{i=0}^{8g-6} \IC_B (\Lambda_B^{i} )[-i] ,
        \\
        \mathscr{S}_\Sigma &\colonequals \bigoplus_{i=0}^{4g} \IC_\Sigma (\Lambda_\Sigma^{i})[-i] ,
        \\
        \mathscr{S}_\Sigma(\mathscr{L}) &\colonequals \bigoplus_{i=0}^{4g} \IC_\Sigma (\Lambda_\Sigma^{i} \otimes \mathscr{L})[-i] ,
        \\  
        \mathscr{S}_\Delta &\colonequals \bigoplus_{i=0}^{2g} \IC_\Delta (\Lambda_\Delta^{i})[-i] .
    \end{align*}
    
    The result we are aiming for is already known over the reduced locus.
    \begin{theorem}
    \label{thm: DT for n m - over red locus}
        In \(\Der^\mathrm{b}\MHM(B\setminus \Sigma)\), we have
        \begin{align}
        \label{eq: DT for n - over red locus}
            (\mathrm{R} n_* \mathbb{Q}_N)|_{B\setminus\Delta} &\simeq \mathscr{S}_B|_{B\setminus\Delta} \oplus \mathscr{S}_\Sigma(\mathscr{L}) \langle 2g-3 \rangle|_{B\setminus\Sigma} \\
        \label{eq: DT for m - over red locus}
            (\mathrm{R} m_* \IC_M)|_{B\setminus\Delta} &\simeq \mathscr{S}_B|_{B\setminus\Delta} 
        \end{align}
    \end{theorem}

    \begin{proof}
        This is the main result of \cite[Thm.\ 1.1]{MauriMigliorini-HodgetosingularCorrespondenceReduced-2024}, specialized to rank 2. The statement is formulated in terms of Higgs bundles, but it still applies in the case of the Beauville--Mukai system (§10.3 in \textit{loc.~cit.}).
    \end{proof}

    The rest of the paper will be dedicated to extending this result over the whole base \(B\) by studying the non-reduced locus \(\Delta\).

\subsection{Auxiliary Decomposition Theorems}

    Before dealing with our case of interest, we give some simpler results which will aid us in computations. 
    The simplest case is that of Mukai vector \((0,H,\chi)\). 
    \begin{notation}
        We denote \(N' = M_S(0,H,\chi)\), \(B' = |H|\) the total and base space and 
        \[
            n' \colon N' \to B'
        \]
        the Beauville--Mukai system associated to the Mukai vector \((0,H,\chi)\).

        We leave the dependence on \(\chi\) implicit, since it does not influence the shape of the Decomposition Theorem.
    \end{notation}
    
    The total space \(N'\) is smooth (deformation equivalent to \(S^{[g]}\)). Since all curves in \(|H|\) are integral, all the fibers of \(n'\) are irreducible. The decomposition theorem \ref{thm: Ngo DT} is thus immediately established: only the fully supported string appears which, via the isomorphism \(\Delta \simeq B'\), can be identified with \(\mathscr{S}_\Delta\).

    \begin{theorem}[Decomposition Thorem for \(n'\)]
        There is an isomorphism in \(\Der^\mathrm{b}\MHM(B)\):
        \begin{equation}
        \label{eq: DT for n'}
            \mathrm{R} n'_*\mathbb{Q}_{N'} \simeq \mathscr{S}_\Delta .
        \end{equation}
    \end{theorem}

    Next, we consider the Lagrangian fibration given by the product \(n'\times n'\):
    \[
        n'^2 \colon N'\times N' \to B'\times B'.
    \]
    and, quotienting by the \(\mathbb{Z}/2\mathbb{Z}\) action permuting the factors, we get the commutative square
    \[\begin{tikzcd}
    	{N'\times N'} & {B'\times B'} \\
    	{\Sym^2 (N')} & {\Sym^2 (B')\simeq \Sigma.}
    	\arrow["{n'^2}", from=1-1, to=1-2]
    	\arrow["{p}"', from=1-1, to=2-1]
    	\arrow["{s}"', from=1-1, to=2-2]
    	\arrow["q", from=1-2, to=2-2]
    	\arrow["{n'^{(2)}}"', from=2-1, to=2-2]
    \end{tikzcd}\] 
    Note that \(N'^{(2)}\) is not smooth, but since it has quotient singularities one still has \(\IC_{N'^{(2)}} = \mathbb{Q}_{N'^{(2)}}\).

    \begin{theorem}[Decomposition Theorem for \(n'^2\), \(s\) and \(n'^{(2)}\)]
    \label{thm: auxiliary DTs for n'^2 s n'^(2)}
        There are isomorphisms
        \begin{equation}
        \label{eq: DT for n'^2}
            \mathrm{R} n'^2_*\mathbb{Q}_{N'\times N'} \simeq \mathscr{S}_\Delta \boxtimes \mathscr{S}_\Delta
        \end{equation}
        in \(\Der^\mathrm{b}\MHM(B')\) and  
        \begin{align}
        \label{eq: DT for s}
            \mathrm{R} s_* \mathbb{Q}_{N'^2} &\simeq \mathscr{S}_\Sigma \oplus \mathscr{S}_\Sigma(\mathscr{L}), \\
        \label{eq: DT for n'^(2)}
            \mathrm{R} n'^{(2)}_* \mathbb{Q}_{N'^{(2)}} &\simeq \mathscr{S}_\Sigma
        \end{align}
        in \(\Der^\mathrm{b}\MHM(\Sigma)\).
    \end{theorem}

    \begin{proof}
        Taking the box product of \eqref{eq: DT for n'} with itself gives, by the Künneth formula, \eqref{eq: DT for n'^2}. Composing \eqref{eq: DT for n'^2} with \(\mathrm{R} q_* = q_*\) gives \eqref{eq: DT for s} and taking the  \(\mathbb{Z}/2\mathbb{Z}\)-invariant part yields \eqref{eq: DT for n'^(2)}.
    \end{proof}

    We can combine these partial results to give a first improvement of \cref{thm: DT for n m - over red locus} to the whole base. 

    \begin{lemma}
    \label{lem: Ngo DT for n m - up to epsilon}
        In \(\Der^\mathrm{b}\MHM(B)\), there are isomorphisms
        \begin{align}
        \label{eq: DT for n - up to epsilon}
            \mathrm{R} n_* \mathbb{Q}_N &\simeq \mathscr{S}_B \oplus \mathscr{S}_\Sigma(\mathscr{L}) \langle 2g-3 \rangle \oplus \mathscr{S}_\Delta^{\oplus\epsilon} \langle 3g-3 \rangle , \\
        \label{eq: DT for m - up to epsilon}
            \mathrm{R} m_* \IC_M &\simeq \mathscr{S}_B \oplus \mathscr{S}_\Delta^{\oplus\epsilon} \langle 3g-3 \rangle ,
        \end{align}
        for the same integer \(\epsilon \in \{ 0,1,\dots,g-1 \} \).
    \end{lemma}

    \begin{proof}
        By \cref{prop: Rtop over the non red locus} \(\mathrm{R}^{8g-6} n_* \mathbb{Q}\), \(\mathrm{R}^{8g-6} m_* \mathbb{Q}\) have no summands properly contained in \(\Delta\). By \cref{thm: Ngo DT}~\ref{item: R^top contains supports of Ngo DT}, if an extra string appears in the Decomposition Theorem for \(n\) or \(m\), it is supported on the whole \(\Delta\). This means that we can improve \cref{thm: DT for n m - over red locus} to
        \begin{align*}
            \mathrm{R} n_* \mathbb{Q}_N &\simeq \mathscr{S}_B \oplus \mathscr{S}_\Sigma(\mathscr{L}) \langle 2g-3 \rangle \oplus \mathscr{S}_\Delta^{\oplus\epsilon_n} \langle 3g-3 \rangle , \\
            \mathrm{R} m_* \IC_M &\simeq \mathscr{S}_B \oplus \mathscr{S}_\Delta^{\oplus\epsilon_m} \langle 3g-3 \rangle ,
        \end{align*}
        for two integers \(\epsilon_n,\epsilon_m \in \{0,1,\dots,g\}\), not necessary equal a priori. Recall that \(\langle \bullet \rangle = [-2\bullet](-\bullet)\); from now on for the rest of the proof, we omit writing Tate twists. 
        
        By taking \(\localcoh^{8g-6}\) of both of the previous equations and restricting to \( \Delta \), we get
        \begin{align*}
            \mathbb{Q}_\Delta^{\oplus g} \simeq (\mathrm{R}^{8g-6} n_* \mathbb{Q})|_\Delta 
            &\simeq \localcoh^{8g-6} (\mathscr{S}_B)|_{\Delta} \oplus \localcoh^{4g}( \mathscr{S}_\Sigma(\mathscr{L}) ) \oplus \localcoh^{2g}( \mathscr{S}_\Delta )^{\oplus \epsilon_n} \\
            \mathbb{Q}_\Delta^{\oplus g} \simeq (\mathrm{R}^{8g-6} m_* \mathbb{Q})|_\Delta 
            &\simeq \localcoh^{8g-6} (\mathscr{S}_B)|_{\Delta} \oplus \localcoh^{2g}( \mathscr{S}_\Delta )^{\oplus \epsilon_n}
        \end{align*}
        where again \( (\mathrm{R}^{8g-6} n_* \mathbb{Q})|_\Delta \simeq (\mathrm{R}^{8g-6} m_* \mathbb{Q})|_\Delta \simeq \mathbb{Q}_\Delta^{\oplus g}\) by \cref{prop: Rtop over the non red locus}.
        
        We can see that \(\localcoh^{4g}( \mathscr{S}_\Sigma(\mathscr{L}) )|_\Delta \) vanishes by considering \eqref{eq: DT for s} and \eqref{eq: DT for n'^(2)}: taking \(\localcoh^{4g}\) of both sides and restricting to \(\Delta\), 
        \begin{align*}
            \mathbb{Q}_\Delta \simeq (\mathrm{R}^{4g} s_*\mathbb{Q})|_\Delta 
            &\simeq \localcoh^{4g}(\mathscr{S}_\Sigma)|_\Delta \oplus  \localcoh^{4g}(\mathscr{S}_\Sigma(\mathscr{L}))|_\Delta , \\
            \mathbb{Q}_\Delta \simeq (\mathrm{R}^{4g} n'^{(2)}_*\mathbb{Q})|_\Delta 
            &\simeq \localcoh^{4g}(\mathscr{S}_\Sigma)|_\Delta ,
        \end{align*}
        which implies \(\localcoh^{4g}( \mathscr{S}_\Sigma(\mathscr{L}) )|_\Delta = 0\). In particular, this means that \(\epsilon_n = \epsilon_m\) as they both coincide with the integer
        \[
            \epsilon_n = \epsilon_m = g - \rank \left( \localcoh^{8g-6} (\mathscr{S}_B)|_{\Delta} \right) \equalscolon \epsilon ,
        \]
        where \( \rank \left( \localcoh^{8g-6} (\mathscr{S}_B)|_{\Delta} \right) \) is taken at a general point of \( \Delta \). Since \( \Lambda_B^{8g-6} = \mathbb{Q}_{B^\circ} \), the string \( \mathscr{S}_B \) contains as direct summand \( \mathbb{Q}_B[-8g+6] = \IC_B(\Lambda_B^{8g-6})[-8g+6] \) and the value of the above rank is at least 1.
    \end{proof}

    This Lemma is analogous to \cite[Prop.\ 5.7.2]{deCataldoRapagnettaSacca-HodgeNumbersOGrady-2021}. In the next section, we will be able to further refine this result by showing that actually \(\epsilon = 0\). We do this via a deformation argument: in \cite{DonagiEinLazarsfeld-NilpotentConesSheaves-1997} Donagi, Ein, and Lazarsfeld build a degeneration of the Beauville--Mukai system to the Hitchin system, for which the full Decomposition Theorem is known in rank 2. We use this deformation to compare the two decomposition theorems. Since \(\epsilon\) is the same in both Decomposition Theorems, we only need to prove this vanishing for the Beauville--Mukai system \(n\), which has smooth total space.


\subsection{Review of the Hitchin fibration}

    Before introducing the relevant deformation, we give a quick overview of the Hitchin fibration. We omit many details, giving only the strictly necessary for what follows. Recall that we assume the divisor \(H \subset S\) to be smooth. 
    
    An \emph{Higgs bundle} on the \(H\) is a pair \((E,\phi)\) where \(E\) is a vector bundle and \(\phi \colon E \to E \otimes \omega_H\). We let  \(M^\mathrm{Dol}_H(2,\chi)\) be the \emph{Dolbeault moduli space} of polystable Higgs bundles of rank 2 and Euler characteristic \(\chi\) on \(H\). For the construction, see \cite{Nitsure-ModuliSpaceSemistable-1991,Simpson-ModuliRepresentationsFundamental-1994b}. Analogously to the Mukai space, \(M^\mathrm{Dol}_H(2,\chi)\) has dimension \(8g-6\) and is smooth if \(\chi\) is odd while it is a normal variety if \(\chi\) is even \cite[Cor.~11.7]{Simpson-ModuliRepresentationsFundamental-1994c}. Over the smooth locus of stable Higgs bundles, \(M^\mathrm{Dol}_H(2,\chi)\) can be endowed with a symplectic form \cite[§6]{Hitchin-SelfDualityEquationsRiemann-1987} making it into a (possibly singular) symplectic variety in the sense of \cref{def: symplectic variety} \cite[Thm.~4.6]{Tirelli-SymplecticResolutionsHiggs-2018}. Taking the characteristic polynomial of the Higgs field defines the \emph{Hitchin fibration}
    \begin{align}
    \label{eq: Hitchin fibration rk 2}
        h \colon M^\mathrm{Dol}_H(2,\chi) &\to \Hcoh^0(H,\omega_H) \oplus \Hcoh^0(H,\omega_H^{\otimes 2}) \\
        (E,\phi) &\mapsto (\tr\phi, \det\phi) . \nonumber
    \end{align}
    This map is Lagrangian for the symplectic form on \(N^\mathrm{Dol}_H(2,\chi)\) \cite{Hitchin-StableBundlesIntegrable-1987}. We write \( A \colonequals \Hcoh^0(H,\omega_H) \oplus \Hcoh^0(H,\omega_H^{\otimes 2}) \) for the Hitchin base. 
    
    Denote \(\pi \colon T^\vee\! H = \operatorname{Tot} (\omega_H) \to H\) the total space of the cotangent bundle of \(H\), and \(\overline{T^\vee\! H} \colonequals \mathbb{P}(\omega_H\oplus \O_H)\) its compactification obtained by adding the section at infinity. The ribbon \( 2H \), described by the short exact sequence
    \[
        0 \to \omega_H^\vee \to \O_{2H} \to \O_H \to 0,
    \]
    can be identified with the ribbon of twice the zero section of \( T^\vee\! H \).
    Let \(|2H|_{T^\vee\! H}\) denote the set of curves inside \( T^\vee\! H \) which are linearly equivalent to \( 2H \subset T^\vee\! H \); equivalently, \(|2H|_{T^\vee\! H}\) can be identified with the locus of curves in the linear system of \( 2H \subset \overline{T^\vee\! H} \) which do not meet the section at infinity. To avoid any confusion with \( |2H|_{T^\vee\! H} \simeq \mathbb{A}^{4g-3} \), we will write from now on \( |2H|_S \simeq \mathbb{P}^{4g-3} \) for the linear system of \(2H\subset S\)
    
    Let \(\mathcal{C} \to |2H|_{T^\vee\! H}\) be the universal curve. We consider, as in \cref{subsection: compactified Jacobians}, the relative compactified Jacobian 
    \(
        \mathcal{M}_{\mathcal{C}/|2H|_{T^\vee\! H}}(1,\chi) \to |2H|_{T^\vee\! H}
    \)
    parameterizing torsion-free sheaves of rank 1 on the fibers of \(\mathcal{C} \to |2H|_{T^\vee\! H}\). Via the \emph{BNR correspondence} \cite{Hitchin-StableBundlesIntegrable-1987,BeauvilleRamananNarasimhan-SpectralCurvesGeneralised-1989,Schaub-CourbesSpectralesCompactifications-1998} we  have an isomorphism \(N^\mathrm{Dol}_H(2,\chi) \simeq \mathcal{M}_{\mathcal{C}/|2H|_{T^\vee\! H}}(1,\chi)\) and the Hitchin morphism \eqref{eq: Hitchin fibration rk 2} is identified with the structure map 
    \begin{equation}
    \label{eq: Hitchin fibr as rel comp Jac}
        \mathcal{M}_{\mathcal{C}/|2H|_{T^\vee\! H}}(1,\chi) \to |2H|_{T^\vee\! H} \simeq A.
    \end{equation}
    Let \(\lambda \in \Hcoh^0(T^\vee\! H,\pi^*\omega_C)\) be the tautological section. We conflate a point \((a_1,a_2)\in A\) with the corresponding \emph{spectral curve} in \(|2H|_{T^\vee\! H}\) defined by the vanishing of \(\lambda^2-\pi^*a_1\lambda+\pi^*a_2\). There is a map
    \begin{align*}
        \Hcoh^0(C,\omega_C)^{\oplus 2} &\to A \\
        (a_1,a_1') &\mapsto \{(\lambda-\pi^*a_1)(\lambda-\pi^*a_1')=0\},
    \end{align*}
    whose image \(\Sigma_A\) corresponds precisely to the locus of non integral curves in \(A\). Similarly, the subset of curves of equation \((\lambda-\pi^*a_1)^2\) defines the locus of ribbons \(\Delta_A\), and the equation \(\lambda^2\) defines twice the zero section \(2H \subset T^\vee\! H\). Note however that, distinctly from their analogs in the Beauville--Mukai system, the components of the curves in \(\Sigma_A\setminus\Delta_A\) are both smooth, and the ribbons in \(\Delta_A\) all have smooth reduction. 

    From the presentation as relative moduli space it is clear that we have an action
    \[
        \Pic^0({\mathcal{C}/|2H|_{T^\vee\! H}}) \times_A M^\mathrm{Dol}_H(2,\chi) \to M^\mathrm{Dol}_H(2,\chi) ;
    \]
    this allows to endow the Hitchin fibration with the structure of Ngô fibration as in \cref{subsection: Ngo Decomposition Theorem}. The relevant Ngô strings \(\mathscr{S}_A\), \(\mathscr{S}_{\Sigma_A}(\mathscr{L})\) are defined analogously to the previous section, where \(\mathscr{L}\) is again the local system of rank 1 and monodromy \(-1\) on \(\Sigma_A\setminus\Delta_A\).
    
    For the study of the Decomposition Theorem for \(h\) we have an additional \(\mathbb{C}^\times\) action which scales the Higgs field. This action is not available in the Beauville--Mukai system, and allows full determination of the rank 2 case.
    \begin{theorem}
        \label{thm: DT for Hitchin rk 2}
        The Decomposition Theorem for the Hitchin system in rank 2 gives isomorphisms in \(\Der^\mathrm{b}\MHM(A)\):
        \begin{align}
        \label{eq: DT for Hitchin rk 2 - chi odd}
            \mathrm{R} h_* \mathbb{Q}_{M^\mathrm{Dol}_H(2,\chi)} &= \mathscr{S}_{A} \oplus \mathscr{S}_{\Sigma_A}(\mathscr{L}) \langle 2g-3 \rangle & \text{if \(\chi\) is odd;} \\
        \label{eq: DT for Hitchin rk 2 - chi even}
            \mathrm{R} h_* \IC_{M^\mathrm{Dol}_H(2,\chi)} &= \mathscr{S}_{A} & \text{if \(\chi\) is even.}
        \end{align}
    \end{theorem}

    \begin{proof}
        {\cite[Thm.~1.7]{MauriMigliorini-HodgetosingularCorrespondenceReduced-2024}}
    \end{proof}

    \begin{notation}
        As stated before, it will be sufficient for us to only work with the smooth case of \(\chi\) odd. Therefore, we let \(N^\mathrm{Dol} \colonequals M^\mathrm{Dol}_H(2,\chi) \) denote the Dolbeault moduli space for \emph{\(\chi\) odd},
        \[
            h \colon N^\mathrm{Dol} \to A
        \]
        the Hitchin fibration.
    \end{notation}
    

\subsection{The DEL deformation}

    Let \(\mathbb{A}^1\) be the affine line with coordinate \(t\). Let
    \[
        \mathcal{S} \colonequals \operatorname{Bl}_{H \times 0} ( S \times \mathbb{A}^1 ) \setminus ( S \times 0 ) \to \mathbb{A}^1 
    \]
    be the total space of the \emph{degeneration to the normal cone} associated to the embedding \( H \subset S \). The central fiber is 
    \[
        \mathcal{S}_0 = T^\vee\! H \mapsto 0 \in \mathbb{A}^1 ,
    \]
    while restricting over \( \mathbb{A}^1 \setminus 0 \) gives a trivial fibration
    \[
        \mathcal{S}|_{ \mathbb{A}^1 \setminus 0} = S \times ( \mathbb{A}^1 \setminus 0) \to \mathbb{A}^1 \setminus 0 .
    \]
    
    Set \(\mathcal{H}\) to be the divisor \(H\times\mathbb{A}^1 \subset \mathcal{S}\); there is a relative linear system 
    \[
        |2\mathcal{H}|_{\mathcal{S}/\mathbb{A}^1} \to \mathbb{A}^1
    \] 
    whose fiber over \(t\neq 0\) equal to \(|2H|_S\) and central fiber \(|2H|_{T^\vee\! H}\). The universal divisor \(\mathcal{C}\) over \(|2\mathcal{H}|_{\mathcal{S}/\mathbb{A}^1}\) restricts to the appropriate universal curve. 
    
    The relative construction of the moduli space of pure semistable sheaves of rank 1 and Euler characteristic \(\chi\) yields the \emph{DEL deformation}, after \cite{DonagiEinLazarsfeld-NilpotentConesSheaves-1997}:
    \begin{equation}
    \label{eq: DEL deformation}
        \begin{tikzcd}
        	{\mathcal{M}_{\mathcal{C}/|2H|_{\mathcal{S}/\mathbb{A}^1}}(1,\chi)} & {|2\mathcal{H}|_{\mathcal{S}/\mathbb{A}^1}} \\
        	& {\mathbb{A}^1}.
        	\arrow["\xi", from=1-1, to=1-2]
        	\arrow[from=1-1, to=2-2]
        	\arrow[from=1-2, to=2-2]
        \end{tikzcd}
    \end{equation}

    \begin{notation}
        We write \(\mathcal{N}\) for \(\mathcal{M}_{\mathcal{C}/|2H|_{\mathcal{S}/\mathbb{A}^1}}(1,\chi)\) and \(\mathcal{B}\) for \(|2\mathcal{H}|_{\mathcal{S}/\mathbb{A}^1}\), so \eqref{eq: DEL deformation} becomes
        \[
        \begin{tikzcd}
        	{\mathcal{N}} & {\mathcal{B}} \\
        	& {\mathbb{A}^1.}
        	\arrow["\xi", from=1-1, to=1-2]
        	\arrow[from=1-1, to=2-2]
        	\arrow[from=1-2, to=2-2]
        \end{tikzcd}
        \]
        We pick \(\chi\) \emph{odd} from here on. 
    \end{notation}
    
    Since \(\mathcal{S}|_{\mathbb{A}^1\setminus0} = S \times (\mathbb{A}^1 \setminus 0)\), by construction the diagram above trivializes as the Beauville--Mukai system over \(\mathbb{A}^1\setminus0\),
    \begin{equation}
    \label{eq: DEL deformation is trivial outside 0}
        \Big(\mathcal{N}|_{\mathbb{A}^1\setminus 0} \xrightarrow{\xi}\mathcal{B}|_{\mathbb{A}^1\setminus 0}\Big) \simeq \Big(N\times (\mathbb{A}^1 \setminus 0) \xrightarrow{n\times\id} B\times (\mathbb{A}^1 \setminus 0)\Big) ,
    \end{equation}
    while the central fiber is the Hitchin system
    \[
        \Big( \mathcal{N}|_0 \xrightarrow{\xi_0} \mathcal{B}|_0 \Big) \simeq \Big( N^\mathrm{Dol} \xrightarrow{h} A \Big) .
    \]
    Hence \(\xi \colon \mathcal{N} \to \mathcal{B}\) is a non-proper deformation of the Beauville--Mukai system to the Hitchin system, as promised. 

    Let \(N_{2H} = M_{2H}(1,\chi)\) be the moduli space of semistable rank 1 torsion-free sheaves on \(2H\). This space is identified with both the fiber \(n^{-1}(2H)\) of the Beauville--Mukai system over \(2H \in B\) and the nilpotent cone \(h^{-1}(2H)\) in the Dolbeault moduli space over \(2H\in A\). The divisor \(2\mathcal{H}=2H\times\mathbb{A}^1\) gives a section \( \sigma \colon \mathbb{A}^1 \to \mathcal B \); along this section, the deformation \(\xi\) trivializes:
    \begin{equation}
        \begin{tikzcd}
            {N_\sigma} &[-2em] {N_{2H}\times\mathbb{A}^1} &[-1em] {\mathcal{N}} \\
            \sigma &[-2em] {\{2H\}\times\mathbb{A}^1} &[-1em] {\mathcal{B}}
            \arrow["{=}"{marking, allow upside down}, draw=none, from=1-1, to=1-2]
            \arrow["\subset"{description}, draw=none, from=1-2, to=1-3]
            \arrow["{\pr_2}"', from=1-2, to=2-2]
            \arrow["\ulcorner"{anchor=center, pos=0.125}, draw=none, from=1-2, to=2-3]
            \arrow["\xi", from=1-3, to=2-3]
            \arrow["{=}"{marking, allow upside down}, draw=none, from=2-1, to=2-2]
            \arrow["\subset"{description}, draw=none, from=2-2, to=2-3]
        \end{tikzcd}
    \end{equation}

    We can now show \(\epsilon = 0\) in \cref{lem: Ngo DT for n m - up to epsilon}. We achieve this by studying the \nameref{thm: classic DT} for the proper map \( \xi \), which gives us a way to compare to compare \cref{thm: DT for Hitchin rk 2} with \cref{lem: Ngo DT for n m - up to epsilon}.

    \begin{theorem}
    \label{thm: Ngo DT for n m}
        There are isomorphisms in \(\Der^\mathrm{b}\MHM(B)\)
        \begin{align}
        \label{eq: DT for n}
            \mathrm{R} n_* \mathbb{Q}_N &\simeq \mathscr{S}_B  \oplus \mathscr{S}_\Sigma(\mathscr{L}) \langle 2g-3\rangle\\
        \label{eq: DT for m}
            \mathrm{R} m_* \IC_M &\simeq \mathscr{S}_B
        \end{align}
    \end{theorem}

    \begin{proof}
        Since the structure map \(\mathcal N \to \mathbb{A}^1\) is flat and has smooth fibers, it is smooth \cite[Thm.~III.10.2]{Hartshorne-AlgebraicGeometry-1977} and so is \( \mathcal{N} \). Thus \( \IC_{\mathcal{N}} = \mathbb{Q}_\mathcal{N} \).

        We omit Tate twists. The DEL deformation is trivial over \( \mathbb{A}^1 \setminus 0 \) \eqref{eq: DEL deformation is trivial outside 0} so its decomposition theorem is given by the box product of \eqref{eq: DT for n - up to epsilon} with \( \mathbb{Q}_{\mathbb{A}^1\setminus0} \), by the Künneth formula:
        \begin{equation*}
            ( \mathrm{R} \xi_* \mathbb{Q}_{\mathcal{N}} )|_{\mathcal{B}\setminus A} =
            \mathrm{R} n_* \mathbb{Q}_N \boxtimes \mathbb{Q}_{\mathbb{A}^1 \setminus 0} \\
            \simeq \Big( \mathscr{S}_B \oplus \mathscr{S}_\Sigma(\mathscr{L}) [-4g+6] \oplus \mathscr{S}_\Delta^{\oplus\epsilon} [-6g+6] \Big) \boxtimes \mathbb{Q}_{\mathbb{A}^1 \setminus 0} .
        \end{equation*}
        Now recall that the string \( \mathscr{S}_\Delta \) contains as direct summand the term \( \IC_{\Delta}( \Lambda_\Delta^{2g} ) [-2g] = \mathbb{Q}_\Delta [-2g] \), so \( ( \mathrm{R} \xi_* \mathbb{Q}_{\mathcal{N}} )|_{\mathcal{B}\setminus A} \) contains as direct summand
        \[
            \mathbb{Q}_\Delta [-2g]^{\oplus \epsilon} [-6g+6] \boxtimes \mathbb{Q}_{\mathbb{A}^1 \setminus 0} = \mathbb{Q}_{\Delta \times (\mathbb{A}^1 \setminus 0)}^{\oplus \epsilon} [-8g+6] ,
        \]
        and, letting \( Z = \overline{\Delta \times (\mathbb{A}^1 \setminus 0)} \) be the closure of \( \Delta \times (\mathbb{A}^1 \setminus 0) \) inside \( \mathcal{B} \),
        \begin{equation*}
            \mathrm{R} \xi_* \mathbb{Q}_{\mathcal{N}}
            \text{ contains as direct summand }
            \IC_{Z}^{\oplus \epsilon}[-8g+6] .
        \end{equation*}
        We restrict to \( A \) to deduce that 
        \begin{equation}
        \label{eq: small summand of DT for Hitchin}
            \IC_{Z}|_{A \cap Z}^{\oplus \epsilon}[-8g+6]
            \text{ appears as direct summand of }
            (\mathrm{R}\xi_*\mathbb{Q}_\mathcal{N})|_A = \mathrm{R}h_*\mathbb{Q}_{N^\mathrm{Dol}}.
        \end{equation}
        By \cref{thm: DT for Hitchin rk 2}, 
        \[ 
            \mathrm{R} h_* \mathbb{Q}_{N^\mathrm{Dol}} \simeq \mathscr{S}_{A} \oplus \mathscr{S}_{\Sigma_A}(\mathscr{L}) [-4g+6] 
        \] 
        admits no summand supported in dimension less than \( 2g > g+1 = \dim Z \), so \eqref{eq: small summand of DT for Hitchin} implies
        \[
            \IC_{Z}|_{A \cap Z}^{\oplus \epsilon}[-8g+6] = 0 .
        \]
        To conclude the proof we just need to show that \( \IC_{Z}|_{A \cap Z} \neq 0 \), for then necessarily \( \epsilon = 0 \). 
        
        Indeed, the section \( \sigma \) is fully contained in \( Z \) so the point \( \sigma_0 = \{2H\} \times 0 \) lies in \( A \cap Z \) which is in particular nonempty. By Deligne's formula \cite[Prop.~2.1.11]{BeilinsonBernsteinDeligneEtAl-FaisceauxPervers-2018}
        \[
            \localcoh^0 ( \IC_Z ) = j_*\mathbb{Q}_{Z \setminus A} ,
        \]
        where \( j \) denotes the open immersion \( Z \setminus A = \Delta \times (\mathbb{A}^1 \setminus 0) \hookrightarrow Z \). Then the stalk of \( \IC_{Z}|_{A \cap Z} \) at \( \sigma_0 \) has nonvanishing cohomology in degree 0,
        \[
            \Hcoh^0 ((\IC_{Z}|_{A \cap Z})_{\sigma_0}) = \Hcoh^0 ((\IC_{Z})_{\sigma_0}) = (j_*\mathbb{Q}_{Z \setminus A})_{\sigma_0} = \mathbb{Q} ,
        \]
        so \( \IC_Z|_{Z \cap A} \neq 0 \).
    \end{proof}

    \begin{remark}
        The proof above deals with the decomposition theorem for \( n \) and then relies on the fact that the integer \( \epsilon \) of \cref{lem: Ngo DT for n m - up to epsilon} is the same in both the decomposition theorems for \( n \) and \( m \), rather than dealing directly with the DEL deformation with \( \chi \) even. Indeed, in the smooth case of \( \chi \) both the intersection complexes of \( \mathcal{N} \) and \( N^\mathrm{Dol} \) are the constant sheaf \( \mathbb{Q} \); we then use the trivial identity \( \mathbb{Q}_\mathcal{N}|_{N^\mathrm{Dol}} = \mathbb{Q}_{N^\mathrm{Dol}} \) to deduce \( (\mathrm{R}\xi_*\mathbb{Q}_\mathcal{N})|_A = \mathrm{R}h_*\mathbb{Q}_{N^\mathrm{Dol}} \) in \eqref{eq: small summand of DT for Hitchin}. In the singular case, this step would fail because of the general principle ``the restriction of the intersection complex to a subvariety is not the intersection complex of the subevariety''. 
    \end{remark}


\subsection{Intersection Betti numbers and Hodge diamond}
\label{subsection: Intersection Betti numbers and Hodge diamond}

    Since \(N\) is deformation equivalent to \(S^{[4g-3]}\), its 
    The Betti and Hodge numbers of variety defomration equivalent to \( S^{[k]} \), for \( k \geq 0 \), are given by \cite[Thm.~2]{GottscheSoergel-PerverseSheavesCohomology-1993}. More precisely, let
    \[
        \mathrm{E}(S^{[k]};u,v) = \sum \hcoh^{p,q}(S^{[k]})u^p v^q
    \]
    be the \emph{Hodge-Deligne polynomial} of \( S^{[k]} \). There is a generating series \cite[Thm.~2.3.14]{Gottsche-HilbertSchemesZeroDimensional-1994}
    \begin{multline*}
        \sum_{k\geq 0} \mathrm{E}(S^{[k]};u,v)t^k = \\
        \prod_{j\geq 1}
        \frac{1}{
        (1-(uv)^{j-1}t^j)
        (1-u^{j+1}v^{j-1}t^j)
        (1-u^{j-1}v^{j+1}t^j)
        (1-(uv)^{j+1}t^j)
        (1-(uv)^jt^j)^{20}
        },
    \end{multline*}
    which allows for computation of the \( \hcoh^{p,q}(S^{[k]}) \) inductively in \( k \). This gives the Hodge diamond of \(N\), deformation equivalent to \(S^{[4g-3]}\), and \(N'\), equivalent to \(S^{[g]}\).

    One can also deduce the Hodge diamond for \(N'^2\) and \(N'^{(2)}\), in the latter case applying a refinement of MacDonalds formulas \cite{Macdonald-PoincarePolynomialSymmetric-1962} for the Poincaré polynomials to the Hodge-Deligne polynomials: 
    \[
        \mathrm{E}(S^{[g]} \times S^{[g]};u,v) = \mathrm{E}(S^{[g]};u,v)^2 \qquad \mathrm{E}(\Sym^2(S^{[g]}) ;u,v) = \frac{1}{2} \big( \mathrm{E}(S^{[g]};u,v)^2 - \mathrm{E}(S^{[g]};u^2,v^2) \big)
    \]

    By combining \cref{thm: Ngo DT for n m} with \cref{thm: auxiliary DTs for n'^2 s n'^(2)}, we can isolate the fully supported Ngô string of \eqref{eq: DT for m}:
    \[
        \mathrm{R} m_*\IC_M = \mathrm{R} n_* \mathbb{Q}_N - \mathrm{R} n'^2_* \mathbb{Q}_{N'^2} \langle 2g-3 \rangle + \mathrm{R} n'^{(2)}_* \mathbb{Q}_{N'^{(2)}} \langle 2g-3 \rangle
    \]
    where the identity takes place in the Grothendieck group of \(\Der^b\MHM(B)\). Taking derived global sections, one can express the intersection cohomology of \(M\) in terms of the cohomology of \(N\), \(N'^2\) and \(N'^{(2)}\):
    \begin{equation}
    \label{eq: IH(M) in terms of better known cohomologies}
        \IHcoh^\bullet(M) = \Hcoh^\bullet(N) - \Hcoh^\bullet(N'^2) \langle 2g-3 \rangle + \Hcoh^\bullet(N'^{(2)}) \langle 2g-3 \rangle
    \end{equation}
    in the Grothendieck group of pure polarizable graded Hodge structures (or simply graded vector spaces, if one is interested only in the Betti numbers). 

    All of the above formulas can be implemented in a simple Python script. 
    The case of \(g=2\) is included in \cite[§6.1]{deCataldoRapagnettaSacca-HodgeNumbersOGrady-2021}. For \(g=3\), the relevant part of the Hodge diamond of \(N\) (type \(\text{K3}^{[9]}\)) is
    \[\begin{array}{rrrrrrrrrrl}
        &&&&&&&&& 1 & \\
        &&&&&&&& 1 & 21 \\
        &&&&&&& 1 & 22 & 254 & \\
        &&&&&& 1 & 22 & 276 & 2278 & \\
        &&&&& 1 & 22 & 277 & 2553 & 16744 & \\
        &&&& 1 & 22 & 277 & 2575 & 19275 & 106305 & \\
        &&& 1 & 22 & 277 & 2576 & 19550 & 125281 & 601727 & \\
        && 1 & 22 & 277 & 2575 & 19550 & 127558 & 721902 & 3087681 & \\
        & 1 & 22 & 276 & 2553 & 19275 & 125281 & 721902 & 3667602 & 14129384 & \\
         1 & 21 & 254 & 2278 & 16744 & 106305 & 601727 & 3087681 & 14129384 & 49079100 & , \\
    \end{array}\]
    that of \(N'^2\) and \(N'^{(2)}\) (types \(\text{K3}^{[3]}\times \text{K3}^{[3]}\) and \(\Sym^2(\text{K3}^{[3]})\)) are
    \[\begin{array}{rrrrrrrl}
        &&&&&& 1 & \\
        &&&&& 2 & 42 & \\
        &&&& 3 & 86 & 949 & \\
        &&& 4 & 128 & 1938 & 14722 & \\
        && 3 & 128 & 2382 & 25896 & 150665 & \\
        & 2 & 86 & 1938 & 25896 & 219060 & 1047128 & \\
         1 & 42 & 949 & 14722 & 150665 & 1047128 & 4275764 & \\
    \end{array}\]
    and 
    \[\begin{array}{rrrrrrrl}
        &&&&&& 1 & \\
        &&&&& 1 & 21 & \\
        &&&& 2 & 43 & 485 & \\
        &&& 2 & 64 & 969 & 7361 & \\
        && 2 & 64 & 1202 & 12948 & 75459 & \\
        & 1 & 43 & 969 & 12948 & 109530 & 523564 & \\
         1 & 21 & 485 & 7361 & 75459 & 523564 & 2138884 & \\
    \end{array}\]
    respectively. Combining these diamonds together as prescribed by \eqref{eq: IH(M) in terms of better known cohomologies} finally gives the Hodge diamond associated to the pure Hodge structure on \(\IHcoh^\bullet(M)\):
    \[\begin{array}{rrrrrrrrrrl}
        &&&&&&&&& 1 & \\
        &&&&&&&& 1 & 21 & \\
        &&&&&&& 1 & 22 & 254 & \\
        &&&&&& 1 & 22 & 276 & 2278 & \\
        &&&&& 1 & 22 & 277 & 2552 & 16723 & \\
        &&&& 1 & 22 & 277 & 2574 & 19232 & 105841 & \\
        &&& 1 & 22 & 277 & 2574 & 19486 & 124312 & 594366 & \\
        && 1 & 22 & 277 & 2574 & 19486 & 126378 & 708954 & 3012475 & \\
        & 1 &  22 & 276 & 2552 & 19232 & 124312 & 708954 & 3558072 & 13605820 & \\
        1 & 21 & 254 & 2278 & 16723 & 105841 & 594366 & 3012475 & 13605820 & 46942220 & . \\
    \end{array}\]
    

\printbibliography

@incollection{AltmanIarrobinoKleiman-IrreducibilityCompactifiedJacobian-1977,
  title = {Irreducibility of the {{Compactified Jacobian}}},
  booktitle = {Real and Complex Singularities, {{Oslo}} 1976},
  author = {Altman, Allen B. and Iarrobino, Anthony and Kleiman, Steven L.},
  editor = {Holm, P.},
  date = {1977},
  pages = {1--12},
  publisher = {Springer Netherlands},
  location = {Dordrecht},
  doi = {10.1007/978-94-010-1289-8_1},
  isbn = {978-94-010-1291-1 978-94-010-1289-8},
  langid = {english}
}

@article{Beauville-SymplecticSingularities-2000,
  title = {Symplectic Singularities},
  author = {Beauville, Arnaud},
  date = {2000-03-01},
  journaltitle = {Invent. math.},
  volume = {139},
  number = {3},
  pages = {541--549},
  issn = {1432-1297},
  doi = {10.1007/s002229900043},
  langid = {english}
}

@article{Beauville-SystemesHamiltoniensCompletement-1991,
  title = {Systèmes Hamiltoniens Complètement Intégrables Associés Aux Surfaces {{K3}}},
  author = {Beauville, Arnaud},
  date = {1991},
  journaltitle = {Symposia Mathematica},
  volume = {32},
  pages = {25--31},
  publisher = {Academic Press}
}

@article{BeauvilleRamananNarasimhan-SpectralCurvesGeneralised-1989,
  title = {Spectral curves and the generalised theta divisor.},
  author = {Beauville, A. and Ramanan, S. and Narasimhan, M. S.},
  date = {1989-01-01},
  journaltitle = {Journal für die reine und angewandte Mathematik},
  volume = {1989},
  number = {398},
  pages = {169--179},
  publisher = {De Gruyter},
  issn = {1435-5345},
  doi = {10.1515/crll.1989.398.169},
  langid = {ngerman}
}

@article{BeilinsonBernsteinDeligneEtAl-FaisceauxPervers-2018,
  title = {Faisceaux {{Pervers}}},
  author = {Beilinson, Alexander and Bernstein, Joseph and Deligne, Pierre and Gabber, Ofer},
  date = {2018-11-06},
  journaltitle = {Astérisque},
  issn = {03031179, 24925926},
  doi = {10.24033/ast.1042}
}

@online{DavisonHennecartKinjoEtAl-HeckeOperatorsSymplectic-2026,
  title = {Hecke Operators on Symplectic Surfaces and \$χ\$-Independence},
  author = {Davison, Ben and Hennecart, Lucien and Kinjo, Tasuki and Schiffmann, Olivier and Vasserot, Eric},
  date = {2026-07-01},
  eprint = {2607.01355},
  eprinttype = {arXiv},
  doi = {10.48550/arXiv.2607.01355},
  pubstate = {prepublished}
}

@online{deCataldoKimSchnell-MeromorphicGroupActions-2026,
  title = {Meromorphic {{Group Actions}} and the {{Support Theorem}} for {{Lagrangian Fibrations}}},
  author = {family=Cataldo, given=Mark Andrea, prefix=de, useprefix=true and Kim, Yoon-Joo and Schnell, Christian},
  date = {2026-07-14},
  eprint = {2607.12312},
  eprinttype = {arXiv},
  eprintclass = {math.AG},
  doi = {10.48550/arXiv.2607.12312},
  pubstate = {prepublished}
}

@online{deCataldoMigliorini-DecompositionTheoremTopology-2009,
  title = {The {{Decomposition Theorem}} and the Topology of Algebraic Maps},
  author = {family=Cataldo, given=Mark Andrea, prefix=de, useprefix=true and Migliorini, Luca},
  date = {2009-04-16},
  eprint = {0712.0349},
  eprinttype = {arXiv},
  eprintclass = {math},
  doi = {10.48550/arXiv.0712.0349},
  langid = {english},
  pubstate = {prepublished}
}

@article{deCataldoRapagnettaSacca-HodgeNumbersOGrady-2021,
  title = {The {{Hodge}} Numbers of {{O}}'{{Grady}} 10 via {{Ngô}} Strings},
  author = {family=Cataldo, given=Mark Andrea A., prefix=de, useprefix=true and Rapagnetta, Antonio and Saccà, Giulia},
  date = {2021-12-01},
  journaltitle = {Journal de Mathématiques Pures et Appliquées},
  volume = {156},
  pages = {125--178},
  issn = {0021-7824},
  doi = {10.1016/j.matpur.2021.10.004},
  shorthand = {dCRS21}
}

@article{Deligne-TheoremeLefschetzCriteres-1968,
  title = {Théorème de Lefschetz et critères de dégénérescence de suites spectrales},
  author = {Deligne, Pierre},
  date = {1968-12-28},
  journaltitle = {Publications Mathématiques de l'IHÉS},
  volume = {35},
  pages = {107--126},
  issn = {1618-1913},
  doi = {10.1007/BF02698925},
  langid = {french}
}

@incollection{DonagiEinLazarsfeld-NilpotentConesSheaves-1997,
  title = {Nilpotent Cones and Sheaves on {{K3}} Surfaces},
  booktitle = {Contemporary {{Mathematics}}},
  author = {Donagi, Ron and Ein, Lawrence and Lazarsfeld, Robert},
  editor = {Kawamata, Yujiro and Shokurov, Vyacheslav V.},
  date = {1997},
  volume = {207},
  pages = {51--61},
  publisher = {American Mathematical Society},
  location = {Providence, Rhode Island},
  doi = {10.1090/conm/207/02719},
  isbn = {978-0-8218-0769-9 978-0-8218-5543-0 978-0-8218-7798-2},
  langid = {english}
}

@article{Drezet-ConditionsDexistenceFaisceaux-2011,
  title = {Sur les conditions d’existence des faisceaux semi-stables sur les courbes multiples primitives},
  author = {Drézet, Jean-Marc},
  date = {2011-02-01},
  journaltitle = {Pacific J. Math.},
  volume = {249},
  number = {2},
  pages = {291--319},
  issn = {0030-8730, 0030-8730},
  doi = {10.2140/pjm.2011.249.291},
  langid = {french}
}

@article{Drezet-FaisceauxCoherentsCourbes-2006,
  title = {Faisceaux Cohérents Sur Les Courbes Multiples},
  author = {Drézet, Jean-Marc},
  date = {2006},
  journaltitle = {Collectanea Mathematica},
  volume = {57},
  number = {2},
  pages = {121--171},
  publisher = {University of Barcelona / Springer Verlag},
  url = {https://hal.science/hal-00742490},
  urldate = {2026-04-23}
}

@article{Drezet-FaisceauxSansTorsion-2009,
  title = {Faisceaux sans torsion et faisceaux quasi localement libres sur les courbes multiples primitives},
  author = {Drézet, Jean–Marc},
  date = {2009-07},
  journaltitle = {Mathematische Nachrichten},
  volume = {282},
  number = {7},
  pages = {919--952},
  issn = {0025-584X, 1522-2616},
  doi = {10.1002/mana.200810781},
  langid = {french}
}

@online{Drezet-NonreducedModuliSpaces-2017,
  title = {Non-Reduced Moduli Spaces of Sheaves on Multiple Curves},
  author = {Drézet, J.-M.},
  date = {2017-05-29},
  eprint = {1705.10634},
  eprinttype = {arXiv},
  eprintclass = {math},
  doi = {10.48550/arXiv.1705.10634},
  pubstate = {prepublished}
}

@book{Eisenbud-CommutativeAlgebra-1995,
  title = {Commutative {{Algebra}}},
  author = {Eisenbud, David},
  date = {1995},
  series = {Graduate {{Texts}} in {{Mathematics}}},
  volume = {150},
  publisher = {Springer},
  location = {New York, NY},
  doi = {10.1007/978-1-4612-5350-1},
  isbn = {978-3-540-78122-6 978-1-4612-5350-1}
}

@book{Gottsche-HilbertSchemesZeroDimensional-1994,
  title = {Hilbert {{Schemes}} of {{Zero-Dimensional Subschemes}} of {{Smooth Varieties}}},
  author = {Göttsche, Lothar},
  date = {1994},
  series = {Lecture {{Notes}} in {{Mathematics}}},
  volume = {1572},
  publisher = {Springer Berlin Heidelberg},
  location = {Berlin, Heidelberg},
  doi = {10.1007/BFb0073491},
  isbn = {978-3-540-57814-7 978-3-540-48338-0},
  langid = {english}
}

@article{GottscheSoergel-PerverseSheavesCohomology-1993,
  title = {Perverse Sheaves and the Cohomology of {{Hilbert}} Schemes of Smooth Algebraic Surfaces},
  author = {Göttsche, Lothar and Soergel, Wolfgang},
  date = {1993-12},
  journaltitle = {Math. Ann.},
  volume = {296},
  number = {1},
  pages = {235--245},
  issn = {0025-5831, 1432-1807},
  doi = {10.1007/BF01445104},
  langid = {english}
}

@book{Hartshorne-AlgebraicGeometry-1977,
  title = {Algebraic {{Geometry}}},
  author = {Hartshorne, Robin},
  date = {1977},
  series = {Graduate {{Texts}} in {{Mathematics}}},
  volume = {52},
  publisher = {Springer},
  location = {New York, NY},
  doi = {10.1007/978-1-4757-3849-0},
  isbn = {978-1-4419-2807-8 978-1-4757-3849-0}
}

@article{Hitchin-SelfDualityEquationsRiemann-1987,
  title = {The {{Self-Duality Equations}} on a {{Riemann Surface}}},
  author = {Hitchin, N. J.},
  date = {1987},
  journaltitle = {Proceedings of the London Mathematical Society},
  volume = {s3-55},
  number = {1},
  pages = {59--126},
  issn = {1460-244X},
  doi = {10.1112/plms/s3-55.1.59},
  langid = {english}
}

@article{Hitchin-StableBundlesIntegrable-1987,
  title = {Stable Bundles and Integrable Systems},
  author = {Hitchin, Nigel},
  date = {1987-01},
  journaltitle = {Duke Mathematical Journal},
  volume = {54},
  number = {1},
  pages = {91--114},
  publisher = {Duke University Press},
  issn = {0012-7094, 1547-7398},
  doi = {10.1215/S0012-7094-87-05408-1},
  langid = {english}
}

@book{HuybrechtsLehn-GeometryModuliSpaces-2010,
  title = {The {{Geometry}} of {{Moduli Spaces}} of {{Sheaves}}},
  author = {Huybrechts, Daniel and Lehn, Manfred},
  date = {2010},
  series = {Cambridge {{Mathematical Library}}},
  edition = {2},
  publisher = {Cambridge University Press},
  location = {Cambridge},
  doi = {10.1017/CBO9780511711985},
  isbn = {978-0-521-13420-0}
}

@article{Iarrobino-PunctualHilbertSchemes-1972,
  title = {Punctual {{Hilbert}} Schemes},
  author = {Iarrobino, A.},
  date = {1972-09},
  journaltitle = {Bulletin of the American Mathematical Society},
  volume = {78},
  number = {5},
  pages = {819--823},
  publisher = {American Mathematical Society},
  issn = {0002-9904, 1936-881X},
  url = {https://projecteuclid.org/journals/bulletin-of-the-american-mathematical-society/volume-78/issue-5/Punctual-Hilbert-schemes/bams/1183534002.full},
  urldate = {2026-12-09},
  langid = {english}
}

@article{KaledinLehnSorger-SingularSymplecticModuli-2006,
  title = {Singular Symplectic Moduli Spaces},
  author = {Kaledin, D. and Lehn, M. and family=Sorger, given=Ch., given-i={{Ch}}},
  date = {2006-06-01},
  journaltitle = {Invent. math.},
  volume = {164},
  number = {3},
  pages = {591--614},
  issn = {1432-1297},
  doi = {10.1007/s00222-005-0484-6},
  langid = {english}
}

@online{LehnSorger-SingulariteOGrady-2006,
  title = {La Singularité de {{O}}'{{Grady}}},
  author = {Lehn, Manfred and Sorger, Christoph},
  date = {2006-03-30},
  eprint = {math/0504182},
  eprinttype = {arXiv},
  doi = {10.48550/arXiv.math/0504182},
  pubstate = {prepublished}
}

@online{Luan-IrreducibleComponentsHilbert-2023,
  title = {Irreducible Components of {{Hilbert}} Scheme of Points on Non-Reduced Curves},
  author = {Luan, Yuze},
  date = {2023-10-23},
  eprint = {2210.01170},
  eprinttype = {arXiv},
  eprintclass = {math},
  doi = {10.48550/arXiv.2210.01170},
  pubstate = {prepublished}
}

@article{Macdonald-PoincarePolynomialSymmetric-1962,
  title = {The {{Poincare Polynomial}} of a {{Symmetric Product}}},
  author = {Macdonald, I. G.},
  date = {1962-10},
  journaltitle = {Mathematical Proceedings of the Cambridge Philosophical Society},
  volume = {58},
  number = {4},
  pages = {563--568},
  issn = {1469-8064, 0305-0041},
  doi = {10.1017/S0305004100040573},
  langid = {english}
}

@article{MaulikShen-$PW$Conjecture$mathrmGL_n$-2024,
  title = {The \${{P}}={{W}}\$ Conjecture for \$\textbackslash mathrm\{{{GL}}\}\_n\$},
  author = {Maulik, Davesh and Shen, Junliang},
  date = {2024-09},
  journaltitle = {Annals of Mathematics},
  volume = {200},
  number = {2},
  pages = {529--556},
  publisher = {Department of Mathematics of Princeton University},
  issn = {0003-486X, 1939-8980},
  doi = {10.4007/annals.2024.200.2.3},
  langid = {english}
}

@article{MauriMigliorini-HodgetosingularCorrespondenceReduced-2024,
  title = {Hodge-to-Singular Correspondence for Reduced Curves},
  author = {Mauri, Mirko and Migliorini, Luca},
  date = {2024-07-23},
  journaltitle = {J. Eur. Math. Soc.},
  volume = {28},
  number = {5},
  pages = {2151--2196},
  issn = {1435-9855, 1435-9863},
  doi = {10.4171/jems/1508},
  langid = {english}
}

@article{meloFineCompactifiedJacobians2017,
  title = {Fine Compactified {{Jacobians}} of Reduced Curves},
  author = {Melo, Margarida and Rapagnetta, Antonio and Viviani, Filippo},
  date = {2017-03-06},
  journaltitle = {Trans. Amer. Math. Soc.},
  volume = {369},
  number = {8},
  pages = {5341--5402},
  issn = {1088-6850, 0002-9947},
  doi = {10.1090/tran/6823},
  langid = {english}
}

@book{Milne-AlgebraicGroupsTheory-2017,
  title = {Algebraic {{Groups}}: {{The Theory}} of {{Group Schemes}} of {{Finite Type}} over a {{Field}}},
  shorttitle = {Algebraic {{Groups}}},
  author = {Milne, J. S.},
  date = {2017-09-21},
  edition = {1},
  publisher = {Cambridge University Press},
  doi = {10.1017/9781316711736},
  isbn = {978-1-107-16748-3 978-1-316-71173-6},
  langid = {english}
}

@thesis{Mozgovyy-EulerNumberOGradys-2006,
  type = {phdthesis},
  title = {The {{Euler}} Number of {{O}}'{{Grady}}'s 10-Dimensional  Symplectic Manifold},
  author = {Mozgovyy, Sergiy},
  date = {2006-10-20},
  institution = {Johannes Gutenberg-Universität},
  location = {Mainz}
}

@article{Mukai-SymplecticStructureModuli-1984,
  title = {Symplectic Structure of the Moduli Space of Sheaves on an Abelian or {{K3}} Surface},
  author = {Mukai, Shigeru},
  date = {1984-02},
  journaltitle = {Invent Math},
  volume = {77},
  number = {1},
  pages = {101--116},
  issn = {0020-9910, 1432-1297},
  doi = {10.1007/BF01389137},
  langid = {english}
}

@article{Ngo-LemmeFondamentalPour-2010,
  title = {Le lemme fondamental pour les algèbres de Lie},
  author = {Ngô, Baochâu},
  date = {2010-06-07},
  journaltitle = {Publications Mathématiques de l'IHÉS},
  volume = {111},
  pages = {1--169},
  issn = {1618-1913},
  doi = {10.1007/s10240-010-0026-7},
  langid = {french}
}

@article{Nitsure-ModuliSpaceSemistable-1991,
  title = {Moduli {{Space}} of {{Semistable Pairs}} on a {{Curve}}},
  author = {Nitsure, Nitin},
  date = {1991},
  journaltitle = {Proceedings of the London Mathematical Society},
  volume = {s3-62},
  number = {2},
  pages = {275--300},
  issn = {1460-244X},
  doi = {10.1112/plms/s3-62.2.275},
  langid = {english}
}

@article{OGrady-DesingularizedModuliSpaces-1999,
  title = {Desingularized Moduli Spaces of Sheaves on a {{K3}}},
  author = {O'Grady, K. G.},
  date = {1999-07-01},
  journaltitle = {Journal für die reine und angewandte Mathematik (Crelles Journal)},
  volume = {1999},
  number = {512},
  pages = {49--117},
  issn = {0075-4102, 1435-5345},
  doi = {10.1515/crll.1999.056}
}

@article{PeregoRapagnetta-DeformationOGradyModuli-2013,
  title = {Deformation of the {{O}}'{{Grady}} Moduli Spaces},
  author = {Perego, Arvid and Rapagnetta, Antonio},
  date = {2013-05-01},
  journaltitle = {Journal für die reine und angewandte Mathematik (Crelles Journal)},
  volume = {2013},
  number = {678},
  pages = {1--34},
  publisher = {De Gruyter},
  issn = {1435-5345},
  doi = {10.1515/CRELLE.2011.191},
  langid = {english}
}

@article{Rego-CompactificationSpaceVector-1982,
  title = {Compactification of the Space of Vector Bundles on a Singular Curve},
  author = {Rego, C. J.},
  date = {1982-12},
  journaltitle = {Commentarii Mathematici Helvetici},
  volume = {57},
  number = {1},
  pages = {226--236},
  issn = {0010-2571, 1420-8946},
  doi = {10.1007/BF02565859},
  langid = {english}
}

@article{Rego-CompactifiedJacobian-1980,
  title = {The Compactified {{Jacobian}}},
  author = {Rego, C. J.},
  date = {1980},
  journaltitle = {Annales scientifiques de l'École Normale Supérieure},
  volume = {13},
  number = {2},
  pages = {211--223},
  issn = {1873-2151},
  doi = {10.24033/asens.1380},
  langid = {english}
}

@article{Saito-MixedHodgeModules-1990,
  title = {Mixed {{Hodge Modules}}},
  author = {Saito, Morihiko},
  date = {1990-04-30},
  journaltitle = {Publications of the Research Institute for Mathematical Sciences},
  volume = {26},
  number = {2},
  pages = {221--333},
  issn = {0034-5318},
  doi = {10.2977/prims/1195171082},
  langid = {english}
}

@article{Saito-ModulesHodgePolarisables-1988,
  title = {Modules de Hodge Polarisables},
  author = {Saito, Morihiko},
  date = {1988-12-31},
  journaltitle = {Publ. Res. Inst. Math. Sci.},
  volume = {24},
  number = {6},
  pages = {849--995},
  issn = {0034-5318, 1663-4926},
  doi = {10.2977/prims/1195173930},
  langid = {french}
}

@thesis{Savarese-CoherentSheavesPrimitive-2019,
  title = {Coherent sheaves on primitive multiple curves and their moduli},
  author = {Savarese, Michele},
  date = {2019},
  institution = {Università di Roma Tre},
  langid = {italian}
}

@online{SavareseViviani-ModuliSheavesRibbons-2025,
  title = {Moduli of Sheaves on Ribbons},
  author = {Savarese, Michele and Viviani, Filippo},
  date = {2025-02-03},
  url = {https://arxiv.org/abs/2502.01412v2},
  langid = {english},
  organization = {arXiv.org}
}

@article{Schaub-CourbesSpectralesCompactifications-1998,
  title = {Courbes spectrales et compactifications de jacobiennes},
  author = {Schaub, Daniel},
  date = {1998-02},
  journaltitle = {Math Z},
  volume = {227},
  number = {2},
  pages = {295--312},
  issn = {0025-5874},
  doi = {10.1007/PL00004377},
  langid = {french}
}

@article{Schwald-FujikiRelationsFibrations-2020,
  title = {Fujiki Relations and Fibrations of Irreducible Symplectic Varieties},
  author = {Schwald, Martin},
  date = {2020-06-19},
  journaltitle = {Épijournal de Géométrie Algébrique},
  volume = {Volume 4},
  pages = {4557},
  issn = {2491-6765},
  doi = {10.46298/epiga.2020.volume4.4557},
  langid = {english}
}

@article{Simpson-ModuliRepresentationsFundamental-1994b,
  title = {Moduli of Representations of the Fundamental Group of a Smooth Projective Variety {{I}}},
  author = {Simpson, Carlos T.},
  date = {1994-12-07},
  journaltitle = {Publications Mathématiques de l'IHÉS},
  volume = {79},
  pages = {47--129},
  issn = {0073-8301, 1618-1913},
  doi = {10.1007/BF02698887},
  langid = {english}
}

@article{Simpson-ModuliRepresentationsFundamental-1994c,
  title = {Moduli of Representations of the Fundamental Group of a Smooth Projective Variety {{II}}},
  author = {Simpson, Carlos T.},
  date = {1994-12-28},
  journaltitle = {Publications Mathématiques de l'IHÉS},
  volume = {80},
  pages = {5--79},
  issn = {1618-1913},
  doi = {10.1007/BF02698895},
  langid = {english}
}

@online{Stacksprojectauthors-StacksProject-,
  title = {The {{Stacks}} Project},
  author = {Stacks project authors, The},
  url = {https://stacks.math.columbia.edu/},
  shorthand = {Stacks}
}

@article{Tirelli-SymplecticResolutionsHiggs-2018,
  title = {Symplectic Resolutions for {{Higgs}} Moduli Spaces},
  author = {Tirelli, Andrea},
  date = {2018-12-12},
  journaltitle = {Proc. Amer. Math. Soc.},
  volume = {147},
  number = {4},
  pages = {1399--1412},
  issn = {0002-9939, 1088-6826},
  doi = {10.1090/proc/14339},
  langid = {english}
}

@article{Yoshioka-ModuliSpacesStable-2001,
  title = {Moduli Spaces of Stable Sheaves on Abelian Surfaces},
  author = {Yoshioka, Köta},
  date = {2001-12-01},
  journaltitle = {Mathematische Annalen},
  volume = {321},
  number = {4},
  pages = {817--884},
  issn = {0025-5831, 1432-1807},
  doi = {10.1007/s002080100255},
  langid = {english}
}

\end{document}